\documentclass[12pt,reqno]{amsart}
\usepackage[shortlabels]{enumitem}
\usepackage{mathtools,amssymb,mathrsfs}
\usepackage[sorted,initials,nobysame]{amsrefs}
\usepackage{etoolbox}
\usepackage[colorlinks,linkcolor=blue,citecolor=blue,urlcolor=red]{hyperref}
\usepackage{xcolor}
\usepackage{orcidlink}
\usepackage{bookmark}

\usepackage{mathptmx} 

\allowdisplaybreaks
\usepackage{needspace}

\makeatletter
\expandafter\patchcmd\csname\string\proof\endcsname{\itshape}{\bfseries}{}{
  \PackageError{kdv_mixing_revision}{Could not set the proof heading font}{Check the amsart proof environment.}}
\makeatother

\usepackage{aliascnt}
\usepackage[T1,OT1]{fontenc}

\newcommand{\R}{\mathbb R}
\newcommand{\C}{\mathbb C}
\newcommand{\E}{\mathbb E}
\newcommand{\D}{\mathcal D}

\newcommand{\supp}{\operatorname{supp}}
\newcommand{\dd}{\,\mathrm d}
\newcommand{\loc}{\mathrm{loc}}
\newcommand{\specp}{\sigma_{\mathrm p}}
\newcommand{\ip}[2]{\left\langle #1,#2\right\rangle}

\newcommand{\one}{\mathbf 1}
\newcommand{\whmu}{\widehat\mu}
\newcommand{\phik}{\Phi^{(k)}}

\theoremstyle{plain}
\numberwithin{equation}{section}
\newtheorem{theorem}{Theorem}[section]
\newaliascnt{lemma}{theorem}
\newtheorem{lemma}[lemma]{Lemma}
\aliascntresetthe{lemma}
\newaliascnt{proposition}{theorem}
\newtheorem{proposition}[proposition]{Proposition}
\aliascntresetthe{proposition}
\newaliascnt{corollary}{theorem}

\aliascntresetthe{corollary}
\theoremstyle{definition}
\newaliascnt{definition}{theorem}

\aliascntresetthe{definition}
\newaliascnt{assumption}{theorem}

\aliascntresetthe{assumption}
\newaliascnt{example}{theorem}

\aliascntresetthe{example}
\theoremstyle{remark}
\newaliascnt{remark}{theorem}
\newtheorem{remark}[remark]{Remark}
\aliascntresetthe{remark}
\theoremstyle{definition}
\newaliascnt{problem}{theorem}

\aliascntresetthe{problem}
\usepackage[capitalize,noabbrev]{cleveref}
\crefname{assumption}{Assumption}{Assumptions}
\Crefname{assumption}{Assumption}{Assumptions}
\crefname{remark}{Remark}{Remarks}
\Crefname{remark}{Remark}{Remarks}

\newcommand{\LeiZhangORCID}{0000-0003-1514-3795}
\hypersetup{pdfstartview={},
 pdftitle={Mixing of the white noise KdV flow on the line},
 pdfauthor={Lei Zhang and Bin Liu},
 pdfsubject={KdV, white noise, mixing, Anderson localization, double commutation}}
\begin{document}
\title[Mixing of the white noise KdV flow]{Mixing of the white noise KdV flow on the line}
\author[Lei Zhang]{Lei Zhang\texorpdfstring{\textsuperscript{\orcidlink{\LeiZhangORCID}}}{}}
\author[Bin Liu]{Bin Liu\texorpdfstring{\textsuperscript{\orcidlink{0000-0002-5852-7599}}}{}}
\address{School of Mathematics and Statistics,
  Hubei Key Laboratory of Engineering Modeling and Scientific Computing,
  Huazhong University of Science and Technology, Wuhan 430074, Hubei, P.R. China.}
\email{\nolinkurl{lei_zhang@hust.edu.cn}}
\email{\nolinkurl{binliu@mail.hust.edu.cn}}
\subjclass[2020]{35Q53, 37K10, 37A25, 60H15, 81Q10}
\keywords{KdV equation; white noise; mixing.}
\date{\today}
\begin{abstract}
We prove that the Korteweg–de Vries flow on the whole line is mixing and hence ergodic with respect to the law of spatial white noise, thereby resolving Conjecture~7.6 of Killip, Murphy, and Vi\c{s}an [\emph{Invent. Math.} 222 (2020), 203--282].  To achieve this goal, we establish the invariance of a \(\sigma\)-finite marked spectral measure under double commutation at the positive eigenvalues of the Lax operator. Together with the local escape property of the corresponding eigenfunctions and the covariance of deformations with regularized Hamiltonian flows, this invariance allows us to reduce mixing to the ergodicity of the deformations through a Hopf-type argument. The required ergodicity is then obtained from a two-scale resolvent expansion, which extracts the spatial translation direction solely from positive energies.
\end{abstract}
\maketitle
\begingroup
\value{tocdepth}=1\relax
\tableofcontents
\endgroup

\section{Introduction}

The Korteweg--de Vries (KdV) equation~\cite{KortewegDeVries} arises as an asymptotic model for the unidirectional propagation of long, small-amplitude surface waves in shallow water when weak nonlinearity and dispersion balance. On the real line, we consider the normalized form
\begin{equation}\label{kdv}
 q_t=-q_{xxx}+6qq_x, \quad (t,x)\in\R\times\R.
\end{equation}
We take the initial datum $q(0,\cdot)$ to be spatial white noise, whose law $\mu$ is the centered Gaussian measure on the space of real tempered distributions with covariance
\[
 \E_\mu\bigl[\langle q,f\rangle\langle q,g\rangle\bigr]
 =\int_{\R}f(x)g(x)\,\dd x,
 \quad f,g\in\mathcal S(\R;\R).
\]
For smooth, decaying solutions, the conserved quantity
\[
 \frac12\int_{\R}q(x)^2\,\dd x
\]
generates \eqref{kdv} through the second Poisson structure in the Magri--Lenard formulation \cite{Magri}, and accordingly, $\mu$ is the associated formal Gibbs measure at inverse temperature one. Since $\mu$-almost every sample belongs to $H^r_{\loc}(\R)$ for every $r<-\frac12$ but does not belong to $H^{-1}(\R)$, the construction of the flow requires a formulation of KdV for nondecaying distributional initial data.

For initial data with the  white-noise law $\mu$, Killip, Murphy, and Vi\c{s}an \cite{KMV} constructed the KdV evolution on the whole line as a limit of regularized Hamiltonian flows. The resulting flow $\Phi_t$ preserves $\mu$, and the associated Koopman operators
\[
 U(t)F=F\circ\Phi_t
\]
form a strongly continuous unitary group on $L^2(\mu)$ by \cite{KMV}*{Corollary~7.5}, so temporal mixing can be expressed as the decay of centered correlations. Such decay holds for spatial translations of white noise \cite{KMV}*{Remark~2.8} and follows directly from the Fourier representation for the linear Airy flow. As pointed out in \cite{KMV}, temporal mixing for the nonlinear KdV flow is substantially more delicate than in the linear setting. In fact, even ergodicity with respect to \(\mu\) was still an open question when their paper was published.  Our main theorem stated below resolves their Conjecture~7.6 by establishing the correlation limit equivalent to weak operator convergence of $U(t)$ to the orthogonal projection onto the constants as $t\to+\infty$.

\begin{theorem}[Mixing of KdV flow]\label{main} 
Let $\Phi_t$ be the white-noise KdV flow on the line constructed in \cite{KMV}.  Then for all $F,G\in L^2(\mu;\C)$, we have
\begin{equation}\label{mix}
\begin{aligned}
 &\lim_{t\to+\infty}\int_{\mathcal S'(\R)}F(\Phi_tq)\overline{G(q)}\,\dd\mu(q)\\
 & \quad=\left(\int_{\mathcal S'(\R)}F(q)\,\dd\mu(q)\right)
 \overline{\left(\int_{\mathcal S'(\R)}G(q)\,\dd\mu(q)\right)}.
\end{aligned}
\end{equation}
\end{theorem}

\subsection{Related work}
On the circle, the global $H^{-1}$ theory of Kappeler and Topalov \cite{KT} provides the solution framework in which Quastel and Valk\'o \cite{QV}, and subsequently Oh \cite{Oh}, proved invariance of white noise. The periodic dynamics retain nonconstant conserved spectral observables and are therefore not ergodic with respect to periodic white noise. On the line, Killip and Vi\c{s}an \cite{KV} established global well-posedness in $H^{-1}(\R)$, while Chapouto, Killip, and Vi\c{s}an \cite{CKV} used the diagonal Green function to prove uniqueness for bounded distributional solutions that are weak-star continuous in time with values in $L^\infty(\R)$. The construction in \cite{KMV} extends the theory to nondecaying white-noise data in weighted Sobolev spaces; in particular, the resulting trajectories satisfy an evolution equation for the reciprocal of the diagonal Green function \cite{KMV}*{Corollary~7.4}.

For infinite-volume Hamiltonian PDEs, Bourgain \cite{Bourgain} constructed invariant dynamics for the one-dimensional defocusing nonlinear Schr\"odinger equation. McKean \cite{McKean,McKeanCorrection} proposed an approach to temporal ergodicity of the sinh-Gordon flow based on an inclusion of tail $\sigma$-fields, although the required inclusion remained open in his correction. For KdV, Forlano, Killip, and Vi\c{s}an \cite{FKV} constructed invariant dynamics by applying the Miura transform to infinite-volume mKdV Gibbs dynamics and derived an evolution equation for the diagonal Green function along the resulting trajectories at negative spectral parameters. The KdV measures in that construction are mutually singular with respect to $\mu$, and the spatial mixing result concerns the underlying mKdV Gibbs field.

Our spectral analysis is based on the Schr\"odinger operator
\[
 L_q=-\partial_x^2+q,
\]
whose isospectral evolution for smooth, decaying KdV data is governed by the Lax equation \cite{Lax}. For white-noise potentials, Fukushima and Nakao \cite{FN} constructed the finite-interval Dirichlet operator through a closed quadratic form. On the line, Dumaz and Labb\'e \cite{DL} proved that the operator almost surely has pure point spectral type, spectrum equal to $\R$, and a countable dense set of simple eigenvalues with exponentially decaying eigenfunctions. We use the finite-volume localization estimates on compact energy intervals from \cite{DL,DLcross}; these estimates concern a different regime from the high-energy analysis in \cite{DLdeloc}.

The connection between KdV and its Schr\"odinger data has been studied through derivatives of squared eigenfunctions in the linearized equation \cite{Sachs} and through Weyl functions in constructions of the flow \cite{Kotani}. The deformation used here is the classical double commutation \cite{Gesztesy,GT}; related finite-interval constructions for distributional potentials appear in the description of isospectral sets by norming constants \cite{HM} and in the Darboux transformations of \cite{Guliyev}. For positive eigenvalues embedded in an absolutely continuous spectrum, Rybkin \cite{RybkinEmbedded} used binary Darboux transformations to construct bounded positon solutions, and continuous versions of this transformation were developed in \cite{RybkinContinuous,RybkinGas}. In the white-noise setting, however, the eigenvalues available for deformation depend on the potential, so the change of variables must be formulated on the space of potentials together with an eigenvalue mark.

\subsection{Main idea of the proof}
For a bounded Lipschitz cylinder observable defined by compactly supported spatial tests, the difference between its values along two KdV trajectories is controlled by finitely many local distributional pairings. To construct suitable pairs of initial data, we choose a positive eigenvalue $\lambda$ of $L_q$ with a real, $L^2$-normalized eigenfunction $\psi_\lambda$ and define
\[
\begin{aligned}
 T_{\lambda,s}q&=q-2\partial_x^2\log\bigl(1+(e^s-1)I_\lambda(x)\bigr), \quad s\in\R,\\
 I_\lambda(x)&=\int_{-\infty}^x\psi_\lambda(y)^2\,\dd y.
\end{aligned}
\]
The bound $0\le I_\lambda\le1$ gives, for $f\in \mathcal{C}_c^\infty(\R)$,
\[
 \bigl|\langle T_{\lambda,s}q-q,f\rangle\bigr|
 \le 2(e^{|s|}-1)\|f'\|_{L^\infty}
 \int_{\supp f}\psi_\lambda(x)^2\,\dd x.
\]
Thus the local size of the deformation is controlled by the mass of the eigenfunction on the support of the test. Comparing the corresponding KdV trajectories therefore requires both an evolution estimate for this local mass and a covariance relation between the deformation and the flow.

We derive the required mass estimate by passing from the regularized Hamiltonian flows of \cite{KMV} to an evolution equation for the diagonal Green function of $L_{\Phi_tq}$. The passage to the limit uses a symmetric regularization of the product of the potential and the spatial derivative of the Green function. Stieltjes inversion then yields an identity for the spectral measures, which can be evaluated at every atom on a common full-measure event despite the density of the point spectrum. Along the trajectory, write $\rho_\lambda=\psi_\lambda^2$ and $\sigma_\lambda=(\psi_\lambda')^2$, setting both quantities equal to zero whenever the eigenvalue is absent; the resulting tested conservation law is
\[
 \partial_t\rho_\lambda
 =\partial_x\bigl(6\sigma_\lambda+6\lambda\rho_\lambda
                    -\partial_x^2\rho_\lambda\bigr).
\]
Testing this identity with spatial cutoffs proves conservation of the total mass of each atom and, consequently, preservation of the point spectrum in the time sense specified below. To obtain local escape, fix a compact interval $\Delta\Subset(0,\infty)$ and set $a=\min\Delta$. We choose an increasing weight $W(x)=\tanh(x/R_0)$ such that $\|W\|_{L^\infty}\le1$ and $|W'''|\le3aW'$. Testing the atom equation against this weight gives, uniformly over the marked eigenvalues in $\Delta$,
\[
 \int_{\R}\int_{\R}W'(x)
 \bigl(6\sigma_\lambda(t,x)+3a\rho_\lambda(t,x)\bigr)
 \,\dd x\,\dd t\le2.
\]
Because $W'$ is bounded below on every compact interval, this estimate implies time integrability of the local eigenfunction mass. The atom equation then gives time integrability of the derivative of its pairing with any compactly supported test. The corresponding absolutely continuous representative must therefore vanish as $t\to\pm\infty$; since it agrees with the spectral mass at the prescribed deterministic times, this proves the local escape statement in Proposition~\ref{escape}.

To compare observables under $\mu$ using these deformations, we retain the eigenvalue as part of the state and equip the pairs $(q,\lambda)$ with the $\sigma$-finite measure
\[
 \dd\widehat\mu_\Delta(q,\lambda)
 =\dd\mu(q)\sum_{\lambda_j(q)\in\Delta}\delta_{\lambda_j(q)}(\dd\lambda).
\]
Our first probabilistic step is to prove invariance of $\widehat\mu_\Delta$ under $(q,\lambda)\mapsto(T_{\lambda,s}q,\lambda)$ for every $s\in\R$. On a finite Dirichlet interval $(-L,L)$, Gaussian integration by parts identifies the divergence of the deformation field $-2\partial_x\psi_{j,L}^2$ with the endpoint flux
\[
 2\bigl(|\psi_{j,L}'(L)|^2-|\psi_{j,L}'(-L)|^2\bigr).
\]
We weight each mark by its local eigenfunction mass and truncate large endpoint derivatives; the finite-volume localization estimates of \cite{DL} then force the boundary error to vanish as $L\to\infty$. Combined with local form estimates, localization also yields tightness of the weighted marked measures. We identify their weak limit through the spectral measures evaluated at a fixed point and then cancel the strictly positive local-mass weight to obtain the marked invariance in Proposition~\ref{markedinv}.

To identify the bounded functions invariant under all positive-energy deformations, we differentiate the marked change-of-variables identity after multiplying a smooth cylinder test by such an invariant observable. Localization and spatial averaging eliminate the boundary term generated by the spatial cutoff, leaving an integration-by-parts identity in directions of the form
\[
 V_h(q)=-2\partial_x\int_{(0,\infty)}h(\lambda)\rho(x,\dd\lambda),
 \quad
 \rho(x,\dd\lambda)=\sum_{\lambda\in\specp(L_q)}
 \psi_\lambda(x)^2\delta_\lambda(\dd\lambda),
\]
where $h\in \mathcal{C}_c^\infty((0,\infty);\R)$. The local escape estimate restricts the argument to positive energies, and the approximation of the translation direction must therefore use only this part of the spectrum. The high-energy resolvent expansions of \cite{KMV}, applied at the two scales $k$ and $2k$, produce the weight
\[
 W_k(\lambda)=\frac{24k^3\lambda}{(\lambda+k^2)(\lambda+4k^2)},
 \quad |W_k(\lambda)|\lesssim\frac{|\lambda|}{|k|}\quad(\lambda\le0).
\]
The factor $\lambda$ arises from cancellation between the two scales, while the density-of-states estimate in \cite{DL} shows that the negative-energy contribution vanishes in the limit. Approximating the remaining positive-energy weight by smooth, compactly supported functions on $(0,\infty)$ gives real functions $h_n$ for which
\[
 \langle V_{h_n}(q),f\rangle\longrightarrow\langle q_x,f\rangle
 \quad\text{in }L^1(\mu)
\]
for each member of any prescribed countable family of real compactly supported smooth spatial tests. Passing to the limit in the integration-by-parts identity and applying it to spatial translates of cylinder functions shows that every bounded common invariant is invariant under spatial translations. Spatial ergodicity of white noise then forces such an invariant to be almost surely constant.

For the dynamical comparison, we prove that double commutation is covariant with the regularized flow for each fixed $k$ and $s$, on a set of full $\widehat\mu_\Delta$-measure that may be chosen for any prescribed countable set of deterministic times. Upper semicontinuity of local eigenfunction mass then permits passage of the comparison estimate to the limiting KdV trajectories. Combining this estimate with local escape, we obtain the following asymptotic equivalence for every compact positive-energy interval $\Delta$, every rational $s$, and every prescribed deterministic sequence $t_n\to+\infty$: 
\[
 \Phi_{t_n}(T_{\lambda,s}q)-\Phi_{t_n}q\longrightarrow0
 \quad\text{in }\D'(\R)
 \quad\text{for $\widehat\mu_\Delta$-almost every }(q,\lambda).
\]
For a bounded Lipschitz cylinder observable $F$, this convergence gives the asymptotic agreement of the two evolved observables needed in the Hopf argument \cite{Coudene,CHT,Ryzhikov}. We test their difference against functions in $L^1(\widehat\mu_\Delta)$, apply the marked change of variables, and sum over the eigenvalue marks to obtain pairings on the original white-noise space. It follows that every weak-star subsequential limit of $F\circ\Phi_{t_n}$ is invariant, in the marked sense, under the positive-energy deformations. Proposition~\ref{ergodic} makes this limit constant, and invariance of $\mu$ under the KdV flow identifies the constant as $\E_\mu F$. Since the sequence $(t_n)$ was arbitrary, density and unitarity extend the resulting decorrelation identity to all observables in Theorem~\ref{main}.

\subsection{Organization and notation}
In Section~\ref{sec:spectral}, we derive the evolution of the spectral measures and prove the local escape estimate. Section~\ref{sec:gauss} establishes invariance of the marked measure under double commutation, while Section~\ref{sec:erg} identifies the bounded common invariants of the positive-energy deformations. Finally, Section~\ref{sec:mix} proves covariance with the regularized dynamics and combines these ingredients to establish mixing.

\begin{itemize}[leftmargin=*,itemsep=2pt,topsep=3pt,parsep=0pt]
\item We use the bilinear distributional pairing $\langle q,f\rangle$, write $u'=\partial_xu$, and set $\langle x\rangle=(1+x^2)^{1/2}$. Spatial translations are defined by $\langle\tau_yq,f\rangle=\langle q,f(\cdot-y)\rangle$. The symbol $\E$ denotes expectation, with $\E_\mu$ used when the underlying measure needs to be specified, and $C$ denotes a positive constant whose value may change from line to line.

\item The notation $\mathcal{C}$ refers to spaces of continuous functions and their differentiable subclasses. Unless indicated otherwise, all spatial function spaces are defined on $\R$, and we use the Fourier transform and Sobolev norms
\[
 \begin{aligned}
 \widehat f(\xi)&=(2\pi)^{-1/2}\int_{\R}e^{-ix\xi}f(x)\,\dd x,\\
 \|f\|_{H^r_\kappa}^2&=\int_{\R}(4\kappa^2+\xi^2)^r|\widehat f(\xi)|^2\,\dd\xi,
  \quad H^r=H^r_1 \quad (r\in\R,\ \kappa>0).
 \end{aligned}
\]

\item The notation $\Delta\Subset O$ means that $\Delta$ is a compact interval contained in the open set $O$. We write $\specp(L_q)$ for the point spectrum of $L_q$ and $L_{q,L}$ for its Dirichlet restriction to $(-L,L)$. Given a real, $L^2$-normalized eigenfunction $\psi_\lambda$, set $\rho_\lambda=\psi_\lambda^2$ and $\sigma_\lambda=(\psi_\lambda')^2$, and denote the associated point measures by $\rho(x,\dd\lambda)$ and $\sigma(x,\dd\lambda)$. A subscript $L$ indicates a finite-volume quantity, while $\sum_{\lambda\in\Delta}$ denotes summation over the eigenvalues of the operator under consideration that lie in $\Delta$.

\item For $z\in\C\setminus\R$, $R_z(q)=(L_q-z)^{-1}$, $g_z(x;q)=R_z(q)(x,x)$, and $w_z$ is the regular diagonal part of the mixed derivative of the resolvent kernel in \eqref{gw}.

\item $q(t)=\Phi_tq$ and $q_k(t)=\phik_tq$ denote the KdV and regularized trajectories, with $k=2^ne^{i\pi/8}$ ($n$ sufficiently large) and $\kappa=|k|$. In \cite{KMV}, $g(x;q,\zeta)=g_{-\zeta^2}(x;q)$, with admissibility of $\zeta$ as in Definition~2.10. The marked transformation is $\widehat T_s(q,\lambda)=(T_{\lambda,s}q,\lambda)$ on the space with measure $\widehat\mu_\Delta$ in \eqref{marked}.
\end{itemize}

Unless stated otherwise, identities along trajectories are understood in the tested sense and hold for almost every time, as well as at every time in a prescribed countable deterministic set, on a common full-measure event that may depend on that set. Numbered references to \cite{KMV} and \cite{DL} refer to the versions listed in the bibliography.

\section{Spectral conservation and local escape}\label{sec:spectral}
\subsection{Local spectral estimates}
For a typical white-noise potential, write $q=b'$, where the continuous primitive $b$ is normalized by $b(0)=0$. We interpret the eigenvalue equation for $L_q=-\partial_x^2+q$ through the quasi-derivative system
\begin{equation}\label{ode}
 u'=bu+v, \quad v'=-(b^2+z)u-bv, \quad v=u'-bu.
\end{equation}
When $b$ is continuous, the first component $u$ is of class $\mathcal{C}^1$; if $b\in L^2_{\loc}$, the system is interpreted in the absolutely continuous sense, as in the Weyl--Titchmarsh theory for distributional potentials \cite{EGNT}. By \cite{DL}*{Theorems 1--2 and Proposition 3.9}, almost surely $L_q$ is limit point at both endpoints and has pure point spectrum equal to $\R$, with simple eigenvalues forming a countable dense subset. For each $\lambda\in\specp(L_q)$, choose a real, $L^2$-normalized eigenfunction $\psi_\lambda$, defined up to sign, and set
\[
 \rho_\lambda(x)=\psi_\lambda(x)^2, \quad
 \sigma_\lambda(x)=\psi_\lambda'(x)^2,
\]
with the corresponding point measures
\[
 \rho(x,\dd\lambda)=\sum_{\lambda\in\specp(L_q)}\rho_\lambda(x)\delta_\lambda(\dd\lambda), \quad
 \sigma(x,\dd\lambda)=\sum_{\lambda\in\specp(L_q)}\sigma_\lambda(x)\delta_\lambda(\dd\lambda).
\]
For the Dirichlet restriction to $(-L,L)$, set
\[
 \rho_{\lambda,L}(x)=\psi_{\lambda,L}(x)^2,
  \quad \sigma_{\lambda,L}(x)=\psi_{\lambda,L}'(x)^2,
\]
and use the subscript $L$ for other finite-volume quantities as well. Throughout, the finite- and infinite-volume operators are coupled by restricting the same white-noise sample to $(-L,L)$.

\begin{lemma}\label{local}
Let $\Delta\Subset\R$ be a compact energy interval. For each bounded interval $J$, all $1\le p<\infty$, and all sufficiently large $L$ containing a fixed neighborhood of $J$,
\begin{equation}\label{locmom}
 \E\left[\left(\sup_{x\in J}\sum_{\lambda\in\Delta}(\rho_{\lambda,L}(x)+\sigma_{\lambda,L}(x))\right)^p\right]\le C_{\Delta,J,p}.
\end{equation}
The same estimate holds for the whole-line operator as well; moreover, for a normalized eigenfunction with $\lambda\in\Delta$, writing $B_j=\sup_{[j-2,j+2]}|b(x)-b(j)|$,
\begin{equation}\label{cacc}
 \int_j^{j+1}|\psi_\lambda'|^2\dd x
 \le C_\Delta(1+B_j^2)\int_{j-2}^{j+2}|\psi_\lambda|^2\dd x.
\end{equation}
If $b$ is only in $L^2$ locally, the same assertion holds with a fixed polynomial in its local $L^2$ norm in place of $1+B_j^2$.
\end{lemma}
\begin{proof}
Choose a cutoff $\eta$ supported in $[j-2,j+2]$ and equal to one on $[j,j+1]$. Testing $-u''+b'u=f$ against $\eta^2\bar u$ and centering the primitive by replacing $b$ with $b-b(j)$, we obtain
\begin{align*}
 \int_{\R}\eta^2|u'|^2\,\dd x
 &\le \left|\int_{\R}f\eta^2\bar u\,\dd x\right|
 +2\int_{\R}|\eta\eta'uu'|\,\dd x\\
 &\quad+2B_j\int_{\R}|\eta\eta'|\,|u|^2\,\dd x
 +2B_j\int_{\R}\eta^2|uu'|\,\dd x.
\end{align*}
Taking $f=\lambda u$ and applying Young's inequality gives \eqref{cacc}. If the primitive is only locally in $L^2$, set $w=\eta u$ and $B=\|b\|_{L^2(\supp\eta)}$; the corresponding form identity is
\[
 \|w'\|_2^2
 =\Re\int_{\R}f\eta^2\bar u\,\dd x
 +\int_{\R}|\eta'|^2|u|^2\,\dd x
 -\langle b',|w|^2\rangle.
\]
Using $\|w\|_\infty^2\le2\|w\|_2\|w'\|_2$, we obtain
\begin{align*}
 |\langle b',|w|^2\rangle|
 &\le2B\|w\|_\infty\|w'\|_2\\
 &\le CB\|w\|_2^{\frac12}\|w'\|_2^{\frac32}
 \le\frac12\|w'\|_2^2+CB^4\|w\|_2^2.
\end{align*}
This yields a polynomial bound of degree four in the local $L^2$ norm of the primitive. For general $f\in L^2$, the first term in the form identity is controlled by $\|f\|_2\|u\|_2$.

We now take $u$ in the spectral subspace associated with $\Delta$. The bound $\|L_qu\|_2\le \sup_{\lambda\in\Delta}|\lambda|\|u\|_2$, together with the preceding form estimates, gives
\[
 \|u\|_{H^1(J)}\le C_{J,\Delta}(1+B)^m\|u\|_2,
\]
where $B$ is the supremum of the centered primitive on a slightly larger interval. For the quasi-derivative $v=u'-bu$, the identity $v'=-L_qu-bu'$ gives
\begin{align*}
 \|v\|_{L^2(J)}&\le\|u'\|_{L^2(J)}+B\|u\|_{L^2(J)},\\
 \|v'\|_{L^2(J)}&\le\|L_qu\|_{L^2(J)}+B\|u'\|_{L^2(J)}.
\end{align*}
Sobolev embedding, combined with $u'=bu+v$, bounds the point-evaluation functionals $u\mapsto u(x)$ and $u\mapsto u'(x)$ on this subspace by $C_{J,\Delta}(1+B)^{m+2}$, uniformly for $x\in J$. Bessel's inequality then yields
\[
 \sup_{x\in J}\sum_{\lambda\in\Delta}
 \bigl(\rho_\lambda(x)+\sigma_\lambda(x)\bigr)
 \le C_{J,\Delta}(1+B)^{2m+4}.
\]
The argument applies equally to the Dirichlet restrictions whenever $L$ contains the larger interval, and all constants are then independent of $L$. Since the centered Brownian supremum on a fixed bounded interval has moments of every finite order, uniformly with respect to translations, taking moments proves \eqref{locmom}.
\end{proof}

\subsection{Green functions and spectral representations}
Let $u_-$ and $u_+$ be the Weyl solutions at $-\infty$ and $+\infty$, respectively, for $z\notin\R$. Write
\begin{equation}\label{gw}
 W=u_-'u_+-u_-u_+', \quad g_z=\frac{u_-u_+}{W}, \quad w_z=\frac{u_-'u_+'}{W}=\frac{(g_z')^2-1}{4g_z}.
\end{equation}
Since the Wronskian is constant and nonzero, the quasi-derivative equations \eqref{ode} give, in distributions,
\begin{equation}\label{gsecond}
 g_z''=2(q-z)g_z+2w_z,\quad d_z=g_z'-2bg_z,\quad
 d_z'=2w_z-2zg_z-2bg_z'.
\end{equation}
Both $g_z$ and $d_z$ are locally of class $\mathcal{C}^1$. Differentiating $w_z$ with the aid of the quasi-derivative equations for the Weyl solutions gives
\begin{equation}\label{wprime}
 w_z'=g_z(b^2)'+d_zb'-zg_z'.
\end{equation}
Indeed, one may write $w_z=b^2g_z+bd_z+\frac{v_-v_+}{W}$ and differentiate the final product using \eqref{ode}; this gives \eqref{wprime}, with every distributional product on the right interpreted against a $\mathcal{C}^1$ coefficient.

The diagonal resolvent used here agrees with the one constructed in \cite{KMV}. To see this, let $L_{q,L}^{\mathrm{per}}$ denote the periodized restrictions used in that work. If $u$ belongs to the compactly supported operator core of $L_q$ (see \cite{DL}*{Proposition 3.9}), then $L_{q,L}^{\mathrm{per}}u=L_qu$ for all sufficiently large $L$. The vectors $(L_q-z)u$ are dense, and the uniform nonreal resolvent bound $|\Im z|^{-1}$ therefore gives strong resolvent convergence to the limit-point realization. Consequently, the localized operator-norm limit in \cite{KMV}*{Section 5} agrees with the Weyl resolvent on compactly supported inputs, so the corresponding diagonal Green functions coincide. The same identification holds at typical potentials on any prescribed countable collection of deterministic time sections.

We next relate the diagonal Green functions to the spectral measures. The only additional point is to handle the diagonal singularity of the mixed derivative, which we do through the resolvent identity.
\begin{lemma}\label{lem:spectral-representations}
For $\Im z>0$,
\begin{equation}\label{imag}
\begin{aligned}
 \Im g_z(x)
 &=\int_{\R}\frac{\Im z}{|\lambda-z|^2}\,\rho(x,\dd\lambda),\\
 \Im w_z(x)
 &=\int_{\R}\frac{\Im z}{|\lambda-z|^2}\,\sigma(x,\dd\lambda).
\end{aligned}
\end{equation}
Moreover, for every bounded interval $J$,
\begin{equation}\label{herg}
 \E\left[\int_J\int_{\R}\frac{\rho(x,\dd\lambda)+\sigma(x,\dd\lambda)}{1+\lambda^2}\,\dd x\right]<\infty.
\end{equation}
The functions $g_z(x)$ and $w_z(x)$ are Herglotz functions of $z$ in the upper half-plane.
\end{lemma}
\Needspace{5\baselineskip}
\begin{proof} 
Fix a compact spatial interval and take $z\notin\R$. If $u=R_zf$ with $f\in L^2(\R)$, the resolvent bound and the equation $L_qu=f+zu$ imply
\[
 \|u\|_2+\|L_qu\|_2\le C_z\|f\|_2.
\]
Lemma~\ref{local} yields local $H^1$ bounds for $u$ and for the quasi-derivative $v=u'-bu$, with constants proportional to $\|f\|_2$. Hence, for $\|f\|_2\le1$, both $u$ and $v$ have a common local modulus of continuity; because $u'=bu+v$ and $b$ is continuous, the same is true of $u'$. It follows that the evaluation functionals $f\mapsto(R_zf)(x)$ are represented by kernel rows in $L^2(\R)$ that depend continuously differentiably on $x$ in the $L^2$ norm, with the derivative rows representing $f\mapsto(R_zf)'(x)$. This last assertion follows by integrating the derivative evaluation functional over a spatial increment and using its continuity in operator norm.

Since the potential is real and the Green kernel is symmetric, the kernel of $\Im R_z$ is the pointwise imaginary part of the kernel of $R_z$. For $\Im z>0$, the resolvent identity $\Im R_z=(\Im z)R_zR_z^*$ expresses this kernel as $(\Im z)$ times the $L^2$ inner product of the corresponding kernel rows. Differentiating in both spatial variables and taking the diagonal gives
\[
 \Im w_z(x)
 =(\Im z)\int_{\R}|\partial_xR_z(x,y)|^2\,\dd y.
\]
Away from the diagonal, the mixed derivative is the product of the two Weyl derivatives divided by the Wronskian, and its continuous limit at the diagonal is $w_z$. The jump in the first derivative is real and independent of $z$, so it contributes no diagonal distribution to the imaginary part. Applying Parseval's identity to the derivative evaluation functional gives the second formula in \eqref{imag}, because its value on $\psi_\lambda$ is $(\lambda-z)^{-1}\psi_\lambda'(x)$; omitting the derivatives gives the first formula by the same argument.

For fixed $x$, the resolvent identity $R_z=R_{z_0}(1+(z-z_0)R_z)$ shows that both evaluation functionals depend analytically on $z$. The resolvent difference has a kernel expressed through products of the $L^2$ kernel rows, and the operator-norm differentiability of these rows in the spatial variable implies continuity of its mixed derivative at the diagonal. Since the derivative jump is independent of $z$, the corresponding diagonal differences are precisely $g_z-g_{z_0}$ and $w_z-w_{z_0}$, which proves analyticity. In conjunction with \eqref{imag}, this establishes the Herglotz property of both functions. To obtain the required moment bounds, fix $z_*$ in the upper half-plane within the strictly admissible sector of \cite{KMV}. Propositions 5.4 and 5.6 of that work show that $g_{z_*}$ and $g_{z_*}^{-1}$ have moments in $H^s(J)$ for $1<s<\frac32$. Choosing $s>\frac54$ in \eqref{gw} gives moments of $w_{z_*}$ in $L^2(J)$, while \eqref{gsecond} bounds $d_{z_*}$ in $H^1(J)$ and hence $g_{z_*}'$ and $w_{z_*}$ in $L^\infty(J)$ in terms of the local Brownian supremum. These estimates are uniform under spatial translations and imply \eqref{herg}. Recall that a Herglotz function $m$ admits the representation
\[
 m(z)=a_m+b_mz+
 \int_{\R}\left(
 \frac{1}{\lambda-z}-\frac{\lambda}{1+\lambda^2}
 \right)\nu_m(\dd\lambda),
  \quad b_m\ge0,\quad a_m\in\R.
\]
Evaluation at $z_*$ bounds $b_m$ and $\int_{\R}(1+\lambda^2)^{-1}\nu_m(\dd\lambda)$ by a constant multiple of $\Im m(z_*)$, while the real part of the representation bounds $|a_m|$ by a constant multiple of $|m(z_*)|$. On compact subsets of the upper half-plane, the subtracted kernel is bounded by $C(1+\lambda^2)^{-1}$. These estimates yield the asserted local analytic bounds for $m=g_z,w_z$, with the corresponding bounds below the real axis following by conjugation. Finally, the resolvent identity shows that the linear imaginary term in \eqref{imag} vanishes, and identifies the representing measures there with $\rho$ and $\sigma$.
\end{proof}

Once the Green function evolution has been established, the weighted estimate \eqref{herg} in Lemma~\ref{lem:spectral-representations} supplies the domination required for Stieltjes inversion.

\subsection{Evolution of the diagonal resolvent}
We write $q_k(t)=\phik_tq$ for the regularized flow of \cite{KMV}. Put
\begin{equation}\label{coef}
\begin{aligned}
 z_1&=-k^2, \quad z_2=-\bar k^2, \quad
 b_1=8k^5, \quad b_2=8\bar k^5,\\
 c_k&=4\Re k^2, \quad
 a_{k,z}=c_k-\sum_{\ell=1}^2
 \frac{b_\ell g_{z_\ell}}{2(z-z_\ell)}.
\end{aligned}
\end{equation}
The coefficients $b_\ell$ are constants and should be distinguished from the spatial primitive $b$. By \cite{KMV}*{(3.4), (3.5), Proposition 6.7},
\begin{equation}\label{regflow}
\begin{aligned}
 (q_k)_t
 =c_k(q_k)_x+\sum_{\ell=1}^2b_\ell\partial_xg_{z_\ell},\quad
 \partial_t\left(\frac{1}{2g_z}\right)
 =\partial_x\left(\frac{a_{k,z}}{2g_z}\right).
\end{aligned}
\end{equation}
In \eqref{regflow}, all Green functions are evaluated at $q_k(t)$. We first take $z=-\zeta^2$, where $\zeta$ is strictly admissible, $|\zeta|\le10|k|$, and $z\ne z_1,z_2$; the other half-plane follows by conjugation. For each fixed admissible $z$, these conditions hold once $|k|$ is sufficiently large, and for each fixed $k$ they leave a nonempty open set of spectral parameters.

Proposition 6.7(c), (d), together with the identification in the proof of (6.28) of \cite{KMV}, gives continuous local $H^1$ representatives of $g_z$, $g_z^{-1}$, and $g_{z_\ell}$. These representatives agree almost surely with the corresponding line-resolvent observables for almost every time, but we also require this identification at prescribed deterministic times. We use the following elementary consequence of Lusin's theorem: if $X_n\to X$ in probability in a Polish space and all the random variables $X_n,X$ have law $\mu$, then, for every Borel map $F$ into a separable metric space, $F(X_n)\to F(X)$ in probability. Indeed, for any $\varepsilon>0$, Lusin's theorem provides a compact set $K$ with $\mu(K^c)<\varepsilon$ on which $F$ is uniformly continuous, while $\mathbb P(X_n\notin K\text{ or }X\notin K)\le2\varepsilon$.

The Green maps with values in $H^1_{\loc}$ are Borel by the localized resolvent construction in \cite{KMV}*{Section 5}. We may therefore approach any prescribed time by deterministic times at which the identification is already known to hold almost surely; continuity of $q_k$ in weighted $H^{-1}$, stationarity, and the preceding observation then give the same identification at the prescribed time. Taking countable intersections yields the assertion simultaneously on any prescribed countable collection of time sections.

Because $H^1_{\loc}(\R)$ is an algebra, the continuous representatives of $g_z$ and $g_z^{-1}$ have product one at every time and are bounded on compact spacetime rectangles. The reciprocal equation in \eqref{regflow} also gives $\partial_t(1/(2g_z))\in L^2_{\loc}(\R_t\times\R_x)$. We may therefore apply the absolutely continuous chain rule in time and then integrate by parts in space to obtain
\begin{equation}\label{regg}
\begin{aligned}
 \partial_tg_z&=a_{k,z}g_z'-a_{k,z}'g_z,\\
 \partial_t\left(\int_{\R}f(x)g_z(t,x)\,\dd x\right)
 &=\int_{\R}a_{k,z}(t,x)
 \bigl(2f(x)\partial_xg_z(t,x)+f'(x)g_z(t,x)\bigr)\,\dd x,
  \quad f\in \mathcal{C}_c^\infty(\R).
\end{aligned}
\end{equation}
We now pass from \eqref{regg} to the limiting KdV flow. The key point is to identify the limit of the product of the regularized potential with the spatial derivative of the Green function, as established in the next lemma.

\begin{lemma}\label{symm}
Let $M_k=4k^2(-\partial_x^2+4k^2)^{-1}$ with $k$ in the dyadic sequence. For every $f\in \mathcal{C}_c^\infty(\R)$ and fixed admissible $z$,
\begin{equation}\label{product}
 \int_{\R}f(x)(M_kq)(x)g_z'(x)\,\dd x
 \longrightarrow \ip{w_z'+zg_z'}f
 \quad\text{in }L^1(\mu).
\end{equation}
\end{lemma}
\begin{proof}
The convolution kernel of $M_k$ is $K_k(x)=ke^{-2k|x|}$, which is even and has integral one. Since $q=b'$ and $g_z'=2bg_z+d_z$, it is enough to identify the limits of $2g_zb(M_kb)'$ and $d_z(M_kb)'$. For $h\in\mathcal{C}_c^1(\R)$, symmetrization yields
\begin{align*}
 \int_{\R}h(x)b(x)(M_kb)'(x)\,\dd x
 &=\frac12\int_{\R^2}K_k'(x-y)
 \bigl(h(x)-h(y)\bigr)b(x)b(y)\,\dd x\,\dd y\\
 &\longrightarrow-\frac12\int_{\R}h'(x)b(x)^2\,\dd x.
\end{align*}
Indeed,
\[
 \int_{\R}rK_k'(r)\,\dd r=-1,
  \quad
 \sup_{|k|\ge1}\int_{\R}|rK_k'(r)|\,\dd r<\infty.
\]
To justify this limit, choose $J$ containing the support of $h$ and set $r=x-y$. The difference $h(x)-h(x-r)$ vanishes unless at least one of $x$ and $x-r$ lies in $J$, and it satisfies
\[
 |h(x)-h(x-r)|\le\|h'\|_\infty|r|.
\]
If
$
 B=\sup_{x\in\R}\langle x\rangle^{-2}|b(x)|,
$
then on this set $|b(x)b(x-r)|\le C_JB^2\langle r\rangle^4$. Consequently the double integral is bounded by
\[
 C_J\|h'\|_\infty B^2
 \int_{\R}|rK_k'(r)|\langle r\rangle^4\,\dd r,
\]
which is uniform along the chosen ray after the change of variables $r=u/|k|$. The resulting exponential majorant is integrable uniformly in $k$, and the difference quotient converges to $h'(x)$ while $b(x-r)$ converges to $b(x)$. Moreover, the Brownian suprema over consecutive unit intervals, weighted by $\langle x\rangle^{-2}$ and summed over the line, give finite moments of $B$ of every sufficiently small prescribed order. Dominated convergence therefore yields the asserted limit in $L^1(\mu)$.

For the second term, integration by parts shows that the error made by replacing $d_z(M_kb)'$ with $d_zb'$, after testing against $f\in\mathcal{C}_c^\infty(\R)$, is
\[
 -\int_{\R}(fd_z)'(x)\bigl((M_kb)(x)-b(x)\bigr)\,\dd x.
\]
For every continuous primitive with $B<\infty$, the approximate identity $M_kb$ converges uniformly to $b$ on the support of $f$, with its local supremum bounded by $C_fB$. Equation \eqref{gsecond} and the local moment estimates following \eqref{imag} show that $\|(fd_z)'\|_{L^1}$ has finite moments, so the displayed error converges to zero in $L^1(\mu)$. Applying the first limit with $h=fg_z$ and the second with $fd_z$, and using the same moment bounds to obtain an integrable majorant, we conclude by dominated convergence and \eqref{wprime} that \eqref{product} holds. The same argument applies with $k$ replaced by $\bar k$.
\end{proof}

\begin{proposition}\label{greenev}
For the white noise KdV flow of \cite{KMV},
\begin{equation}\label{greenpde}
 \partial_tg_z=\partial_x(6w_z+6zg_z-g_z'')
\end{equation}
in distributions. The integrated identity against a compactly supported spatial test holds for almost every time and for every prescribed countable set of deterministic times, simultaneously for all $z\notin\R$.
\end{proposition}
\Needspace{5\baselineskip}
\begin{proof} 
The resolvent expansion and estimates (7.12)--(7.13) in \cite{KMV} imply that, for every fixed compact interval $J$,
\begin{equation}\label{born}
\begin{aligned}
 g_{-k^2}
 &=\frac{1}{2k}
 -\frac{1}{k}(-\partial_x^2+4k^2)^{-1}q+r_k,\\
 \|r_k\|_{L^2(\mu;L^2(J))}
 &\le C_J|k|^{-4}.
\end{aligned}
\end{equation}
Substitution into \eqref{coef} yields
\begin{align*}
 a_{k,z}
 &=c_{k,z}
 +\frac{k^2}{k^2+z}M_kq
 +\frac{\bar k^2}{\bar k^2+z}M_{\bar k}q
 +\mathcal E_{k,z},\\
 c_{k,z}
 &=c_k-\frac{2k^4}{k^2+z}
 -\frac{2\bar k^4}{\bar k^2+z}
 \longrightarrow4z,\\
 \|\mathcal E_{k,z}\|_{L^2(\mu;L^2(J))}
 &=O(|k|^{-1}).
\end{align*}
The linear term in \eqref{born} is generated by the square of the free resolvent kernel. By (7.12)--(7.13) of \cite{KMV}, the two higher-order terms have local $L^4(\mu;L^4(J))$ norm $O(|k|^{-4})$; multiplication by $k^5/(k^2+z)=O(|k|^3)$ therefore gives the stated error bound. We also have $k^2/(k^2+z)\to1$.

Lemma~\ref{symm}, together with integration by parts, gives uniform $L^1$ bounds for the tested products involving $M_kq$, so the scalar coefficients above may be replaced by their limits. For fixed admissible $z$, the $L^2$ error paired with $2fg_z'+f'g_z$ tends to zero in $L^1(\mu)$. Moreover, the approximate-identity property of $M_k$ on the primitive, followed by integration by parts, gives $\langle M_kq,f'g_z\rangle\to\langle q,f'g_z\rangle$ in $L^1(\mu)$, while Lemma~\ref{symm} controls the remaining terms. The resulting limit is
\begin{align*}
 &4z\int_{\R}\bigl(2f(x)g_z'(x)+f'(x)g_z(x)\bigr)\,\dd x
 +4\ip{w_z'+zg_z'}f+2\ip q{f'g_z}\\
 &=-\int_{\R}f'(x)\bigl(4w_z(x)+8zg_z(x)\bigr)\,\dd x
 +2\ip q{f'g_z}\\
 &=-\int_{\R}f'(x)\bigl(6w_z(x)+6zg_z(x)\bigr)\,\dd x
 +\int_{\R}f'''(x)g_z(x)\,\dd x,
\end{align*}
where we used \eqref{gsecond}.

At every deterministic time $t$, the regularized potential $q_k(t)$ has law $\mu$, so the static error also tends to zero in $L^1(\mu\times[-T,T])$ along the trajectories. It remains to justify passage to the limit in the Green-function observables evaluated on the limiting flow.

For fixed admissible $z$, Propositions 5.4 and 5.6 of \cite{KMV} provide moments of every finite order for the Borel maps $q\mapsto g_z(q)$ and $q\mapsto g_z(q)^{-1}$ with values in $H^1(J)$. Theorem 7.1 of \cite{KMV} gives convergence $q_k(t)\to q(t)$ in probability in a separable weighted $H^{-1}$ space. Applying the common-law observation preceding \eqref{regg} and then using uniform integrability, we obtain, for every $1\le p<\infty$,
\begin{align}
 \|g_z(q_k(t))-g_z(q(t))\|_{L^p(\mu;H^1(J))}
 &\longrightarrow0,\label{greenconv-g}\\
 \|g_z(q_k(t))^{-1}-g_z(q(t))^{-1}\|_{L^p(\mu;H^1(J))}
 &\longrightarrow0.\label{greenconv-inv}
\end{align}
The moment bounds of order $2p$ are uniform in $t$, and hence these convergences remain valid after integration over bounded time intervals; in particular, they identify the limits in (7.14)--(7.15) of \cite{KMV}. If $g_k=g_z(q_k)$ and $g=g_z(q)$, then \eqref{gw} gives, on $J$,
\begin{align*}
 4\|w_z(q_k)-w_z(q)\|_{L^1(J)}
 &\le \|g_k^{-1}-g^{-1}\|_\infty(\|g_k'\|_2^2+|J|)\\
 &\quad+\|g^{-1}\|_\infty\|g_k'-g'\|_2(\|g_k'\|_2+\|g'\|_2).
\end{align*}
Sobolev embedding, H\"older's inequality, and \eqref{greenconv-g} show that $w_z(q_k)\to w_z(q)$ in $L^1(\mu)$ and in $L^1(\mu\times[-T,T])$. We may therefore pass the static limit on the right-hand side of \eqref{regg} through the time integral, while \eqref{greenconv-g} gives convergence of the left-hand side at each deterministic endpoint. The resulting tested integral identity holds almost surely at every prescribed deterministic time and, by joint measurability and Fubini's theorem, for almost every time on a common full-measure event.

Choose countable determining families of spatial tests, dense in $\mathcal{C}^3$ on each fixed compact support, and admissible spectral parameters having an accumulation point in the upper half-plane; include also the prescribed endpoint times. On the resulting common full-measure event, the potentials are typical at every prescribed time and at almost every time, while stationarity ensures time integrability of the local norms of $g_{z_*}$ and $w_{z_*}$. The Herglotz bounds following \eqref{herg} then allow analytic continuation of the integrated identity throughout the upper half-plane. Conjugation and approximation in the spatial test variable complete the argument for all nonreal spectral parameters and compactly supported tests, with the asserted time convention.
\end{proof}

\subsection{Taking spectral atoms}
Proposition~\ref{greenev} and Lemma~\ref{lem:spectral-representations} together imply an evolution law for the spectral measure. Because the eigenvalues are dense, we first formulate the law at the level of individual atoms and only afterward establish conservation of the eigenvalue set.

\begin{lemma}\label{lem:atom-evolution}
Let $q(t)=\Phi_t q$, and let $\rho_\lambda(t,x)$ and $\sigma_\lambda(t,x)$ denote the masses of the spectral measures at $\lambda$, with both set to zero if $\lambda\notin\specp(L_{q(t)})$. Fix any countable set of deterministic times $\mathcal A$ containing zero. For $\mu$-almost every initial potential, simultaneously for every $\lambda\in\R$ and every $f\in \mathcal{C}_c^\infty(\R)$, the identity
\begin{equation}\label{atom}
 \begin{split}
 &\int_{\R}f(x)\rho_\lambda(t,x)\,\dd x
 -\int_{\R}f(x)\rho_\lambda(0,x)\,\dd x\\
 &\quad =\int_0^t\int_{\R}
 \bigl(-6f'(x)\sigma_\lambda(r,x)
 -6\lambda f'(x)\rho_\lambda(r,x)
 +f'''(x)\rho_\lambda(r,x)\bigr)\,\dd x\,\dd r.
 \end{split}
\end{equation}
holds for almost every $t$ and at every $t\in\mathcal A$.
\end{lemma}
\begin{proof}
Given $\varphi\in\mathcal{C}_c^\infty(\R)$, define
\[
 R_\varphi(x)=\int_{\R}\varphi(\lambda)\rho(x,\dd\lambda),
  \quad K_\varphi(x)=\int_{\R}\varphi(\lambda)\sigma(x,\dd\lambda).
\]
We take the imaginary part of the integrated equation \eqref{greenpde} at $z=E+i\varepsilon$ and integrate in $E$ against $\varphi(E)/\pi$. Formula \eqref{imag} and the Poisson-kernel approximation then give the limits $R_\varphi$ and $K_\varphi$. The spectral tails are bounded by $C_\varphi(1+\lambda^2)^{-1}$, so \eqref{herg} and stationarity provide the required space-time integrability.

The resulting identity is
\begin{equation}\label{measurepde}
 \partial_tR_\varphi=\partial_x(6K_\varphi+6R_{\lambda\varphi}-\partial_x^2R_\varphi).
\end{equation}
The term involving $zg_z$ requires a separate estimate. Writing $\Im(zg_z)=E\Im g_z+\varepsilon\Re g_z$, the first term converges to $R_{\lambda\varphi}$. For a Herglotz function $m$ and a compact energy interval $J_E$, its representation yields
\begin{equation}\label{epsm}
 \varepsilon\int_{J_E}|m(E+i\varepsilon)|\,\dd E
 \le C_{J_E,z_*}|m(z_*)|\varepsilon(1+|\log\varepsilon|),
  \quad 0<\varepsilon<\tfrac12.
\end{equation}
To see this, on a slightly larger compact energy interval the integral in $E$ of $|\lambda-E-i\varepsilon|^{-1}$ is $O(1+|\log\varepsilon|)$, whereas outside that interval the subtracted kernel is bounded by $C(1+\lambda^2)^{-1}$. As in Lemma~\ref{lem:spectral-representations}, the constant and linear terms are bounded by $C|m(z_*)|$. The local moment estimates and stationarity allow us to integrate \eqref{epsm} in space and time, showing that the contribution of $\varepsilon\Re g_z$ tends to zero.

We now evaluate the measure-valued identity at eigenvalues that may depend on the initial potential. Fix the countable set $\mathcal A$ from the statement and integrate in time, testing in space against $f$; equation \eqref{measurepde} becomes the following identity of signed measures in $\lambda$:
\begin{align*}
 &\int_{\R}f(x)\bigl(\rho(t,x,\dd\lambda)-\rho(0,x,\dd\lambda)\bigr)\,\dd x\\
 &\quad=\int_0^t\int_{\R}
 \bigl[-6f'(x)\sigma(r,x,\dd\lambda)
       +(f^{(3)}(x)-6\lambda f'(x))\rho(r,x,\dd\lambda)\bigr]\,\dd x\,\dd r.
\end{align*}
The measures on both sides are locally finite by \eqref{herg}, and joint measurability together with Tonelli's theorem justifies the integrations. We choose countable determining families of spectral tests and spatial tests dense in $\mathcal{C}^3$ on each compact support. Intersecting the associated full-measure events over integer time windows and a compact exhaustion of the energy axis gives the measure identity simultaneously for almost every $t$ and every $t\in\mathcal A$. Local total-variation bounds extend the identity to all spatial tests. Since it holds on every Borel subset of the energy axis on this common event, we may evaluate it on any singleton, including an eigenvalue selected by the initial potential, and obtain \eqref{atom}.
\end{proof}

At every time covered by Lemma~\ref{lem:atom-evolution}, stationarity and Fubini's theorem ensure that the operator almost surely has simple pure point spectrum. Consequently, $\int_{\R}\rho_\lambda(t,x)\,\dd x$ is either zero or one. We use \eqref{atom} in the next proposition to prove conservation of this mass and local escape of positive-energy eigenfunctions.

\begin{proposition}\label{escape}
For $\mu$-almost every initial potential, at almost every time and at every time in any prescribed countable deterministic set, $\specp(L_{\Phi_tq})=\specp(L_q)$. Moreover for every compact $\Delta\Subset(0,\infty)$ and bounded interval $J$,
\begin{equation}\label{escapeint}
 \sup_{\lambda\in\specp(L_q)\cap\Delta}
 \int_{\R}\int_J
 \bigl(\sigma_\lambda(t,x)+\rho_\lambda(t,x)\bigr)\,\dd x\,\dd t
 \le C_{J,\Delta}.
\end{equation}
For any prescribed deterministic sequence $t_n\to\pm\infty$, there is a full-measure event on which $\int_J\rho_\lambda(t_n,x)\,\dd x\to0$ for every positive eigenvalue. The event may depend on the time sequence.
\end{proposition}
\begin{proof}
Choose a nonnegative, smooth, even cutoff $\chi$ that equals one on $[-1,1]$, vanishes outside $[-2,2]$, and is nonincreasing on $[0,\infty)$, and define $\chi_R(x)=\chi(x/R)$. Stationarity and the Gaussian tail bound imply
\[
 \E\max_{|j|\le3R}B_j(t)^2\le C\log(2+R).
\]
Hence, along dyadic $R$, summability gives
\begin{equation}\label{tailzero}
 \frac1R\int_{-T}^T
 \left(1+\max_{|j|\le3R}B_j(t)^2\right)\dd t
 \longrightarrow0\quad\text{a.s.}
\end{equation}
Using \eqref{cacc} and bounded overlap, we find that the right-hand side of \eqref{atom}, with $f=\chi_R$, is bounded uniformly over $|t|\le T$ and $\lambda\in\Delta$ by
\[
 C_\Delta\frac1R\int_{-T}^T
 \left(1+\max_{|j|\le3R}B_j(t)^2\right)\dd t
 +O\left(\frac{T}{R}\right).
\]
Letting $R\to\infty$ proves conservation of the total spectral mass, thereby ruling out both disappearance and creation of eigenvalues. Applying the argument on each bounded energy interval and taking a countable exhaustion of $\R$ gives equality of the full point spectra. The same estimate also yields tightness, uniformly over the good times in any compact time interval: for an eigenvalue present initially, conservation of its total mass implies
\[
 \sup_{|t|\le T}\int_{|x|>2R}\rho_\lambda(t,x)\,\dd x
 \longrightarrow0
\]
over the good times.

We now exploit positivity of the energy. Set $a=\min\Delta>0$, choose $R_0^2\ge4/(3a)$, and let $W_0(x)=\tanh(x/R_0)$; then $W_0'>0$ and
\[
 \frac{W_0'''(x)}{W_0'(x)}
 =\frac1{R_0^2}\left(4-6\operatorname{sech}^2(x/R_0)\right),
  \quad |W_0'''|\le3aW_0'.
\]
We test \eqref{atom} against $W_0\chi_R$ and use \eqref{tailzero} to show that all cutoff errors vanish as $R\to\infty$. The term containing $\sigma_\lambda$ is kept on the left-hand side throughout this limit, so the argument does not require global integrability of $|\psi_\lambda'|^2$. Moreover, since
\[
 6\lambda W_0'\chi_R-W_0'''\chi_R
 \ge3aW_0'\chi_R,
\]
the remaining integrands are nonnegative. Monotone convergence, together with
\[
 \left|\int_{\R}W_0(x)\rho_\lambda(t,x)\,\dd x\right|\le1,
\]
gives, for every finite time interval,
\[
 \int_{t_1}^{t_2}\int_{\R}W_0'(x)
 \bigl(6\sigma_\lambda(t,x)+3a\rho_\lambda(t,x)\bigr)
 \,\dd x\,\dd t\le2.
\]
Sending the endpoints to $\pm\infty$ proves \eqref{escapeint}. To deduce local escape, take a nonnegative compactly supported test function $f$ and define
\[
 m_f(t)=\int_{\R}f(x)\rho_\lambda(t,x)\,\dd x,
\]
By \eqref{atom} and \eqref{escapeint}, both $m_f$ and its distributional derivative belong to $L^1(\R)$. Hence its absolutely continuous representative tends to zero as $t\to\pm\infty$ and agrees with the spectral mass at every prescribed time. Choosing $f\ge1$ on $J$ and covering $(0,\infty)$ by countably many compact energy intervals completes the proof of local escape for every positive eigenvalue.
\end{proof}

\section{Gaussian invariance under double commutation}\label{sec:gauss}
\subsection{Double commutation and finite-interval integration by parts}

Fix $L>0$, write $I_L=(-L,L)$, and let $\mu_L$ be white noise on $I_L$. Denote by $\psi_j$ the $j$th normalized Dirichlet eigenfunction and, for $s\in\R$, define
\begin{equation}\label{Tfin}
 \begin{aligned}
 I_j(x)&=\int_{-L}^x\psi_j(y)^2\,\dd y,\\
 T_{j,s}q&=q-2\partial_x^2\log\bigl(1+(e^s-1)I_j(x)\bigr).
 \end{aligned}
\end{equation}
On the line, replacing the lower endpoint by $-\infty$ gives the transformation $T_{\lambda,s}$ associated with a normalized eigenfunction of eigenvalue $\lambda$.

In either setting, suppress the eigenfunction index and write $D_s=1+(e^s-1)I$. Since $0\le I\le1$, the function $D_s$ is bounded above and bounded away from zero, and the double-commutation identities take the form
\begin{align}
 \psi_s&=\frac{e^{\frac{s}{2}}\psi}{D_s},
  \quad I_s=\frac{e^sI}{D_s},\label{newpsi}\\
 \partial_sT_sq&=-2\partial_x(\psi_s^2).\label{newpsi-flow}
\end{align}
The transformed function $\psi_s$ is normalized and retains the eigenvalue of $\psi$. To verify the eigenvalue equation for distributional potentials, set $r_s=D_s'/D_s$; then
\[
 r_s'=\frac{2(e^s-1)\psi\psi'}{D_s}-r_s^2,
  \quad
 \psi_s''=e^{\frac{s}{2}}D_s^{-1}
 \bigl(\psi''-2r_s\psi'+(r_s^2-r_s')\psi\bigr).
\]
The identity $(r_s^2+r_s')\psi=2r_s\psi'$ and the distributional product rule therefore yield
\[
 (-\partial_x^2+q-2r_s'-\lambda)\psi_s=0.
\]
All products are well-defined because the eigenfunctions have local $H^1$ regularity. Integrating $\psi_s^2$ gives the second identity in \eqref{newpsi}, including preservation of the normalization. Direct substitution also gives the group law $T_rT_s=T_{r+s}$, while differentiating $\log D_s$ with respect to $s$ yields \eqref{newpsi-flow}. On $I_L$, simplicity and continuity of the Dirichlet eigenvalues preserve the eigenvalue index $j$. On the line, the localization of the eigenfunction makes the perturbation bounded and decaying, so the limit-point realization is preserved under this bounded perturbation and the transformed eigenfunction is unique up to sign; see also \cite{GT}.

For fixed $L$ and $j$, we shall use the deformation field and the following endpoint quantities
\[
 V_j(q)=-2\partial_x(\psi_j^2), \quad
 B_j^\pm(q)=|\psi_j'(\pm L;q)|^2,\quad
 B_j=B_j^++B_j^-, \quad d_j=2(B_j^+-B_j^-).
\]
The endpoint traces are those of the quasi-derivative, which agree with the ordinary derivatives at Dirichlet endpoints for continuous primitives.

\begin{proposition}\label{finite}
Fix $\frac12<r<1$ and regard white noise on $I_L$ as a Gaussian measure on the real Hilbert space $E_L=H^{-r}(\mathbb T_{2L})$. Let $A$ be the restriction to $E_L$ of a locally $\mathcal{C}^1$ function on $H^{-1}(\mathbb T_{2L})$ that is bounded and vanishes unless $\lambda_j(q)$ lies in a fixed compact interval. Assume, in addition, that $D A(q)[V_j(q)]$ and $A(q)d_j(q)$ are integrable. Then
\begin{equation}\label{finiteibp}
 \int D A(q)[V_j(q)]\,\dd\mu_L(q)
 =-\int A(q)d_j(q)\,\dd\mu_L(q).
\end{equation}
\end{proposition}
\Needspace{5\baselineskip}
\begin{proof} 
Let $P_N$ denote the real Fourier projection on the torus of length $2L$ with range $E_N$, and set $q_N=P_Nq$. We keep the Schr\"odinger boundary condition Dirichlet and define, on $E_N$, the vector field
\[
 V_{j,N}(q_N)=-2P_N\partial_xP_N\psi_j(q_N)^2.
\]
The gradient of the simple eigenvalue $\lambda_j$ restricted to $E_N$ is $P_N\psi_j^2$. Since $P_N\partial_xP_N$ is skew-symmetric and the Hessian of $\lambda_j$ is symmetric, the ordinary divergence of $V_{j,N}$ vanishes. The law $\mu_{L,N}$ of $q_N$ is standard Gaussian in an orthonormal real basis of $E_N$, and its Gaussian divergence is
\begin{align*}
 \operatorname{div}_{\mu_{L,N}}V_{j,N}
 &=2\int_{-L}^Lq_N(x)\partial_x(\psi_j(x)^2)\,\dd x\\
 &=2[\psi_j'^2+\lambda_j\psi_j^2]_{-L}^{L}
 =d_j(q_N).
\end{align*}
Here the projections drop out because $q_N$ is in their range and $\psi_j^2$ has zero boundary values. Finite-dimensional Gaussian integration by parts consequently gives \eqref{finiteibp} with $(q,V_j,\mu_L)$ replaced by $(q_N,V_{j,N},\mu_{L,N})$, initially for compactly supported $\mathcal{C}^1$ test functions on $E_N$.

The one-dimensional product inequality shows that the Dirichlet quadratic form depends continuously on the potential in $H^{-1}(I_L)$ as a form on $H^1_0\times H^1_0$, while Lemma~\ref{local} supplies a locally uniform coercive shift. A contour enclosing only the simple eigenvalue $\lambda_j$ then gives a form resolvent bounded from $H^{-1}$ to $H^1_0$. The Neumann series yields analytic dependence of both the resolvent and its contour projection, viewed as an operator from $L^2$ to $H^1_0$, on nearby potentials. After normalizing the projection of a fixed real eigenfunction, we obtain a locally analytic eigenfunction, with its index fixed by the min--max principle. Thus $\lambda_j$ and $\psi_j^2$ depend locally $\mathcal{C}^1$-smoothly on the periodic $H^{-1}$ potential (using zero extension for Dirichlet tests); in particular, $\psi_j^2$ belongs to periodic $H^1$ and $V_j$ belongs to $L^2$.

To treat the endpoint quantities, choose the mean-zero primitive $b\in L^2(I_L)$, which depends continuously and linearly on the restricted $H^{-1}$ potential, and write $v_j=\psi_j'-b\psi_j$. The preceding eigenfunction dependence shows that $v_j$ is locally $\mathcal{C}^1$ in the potential with values in $L^2$. Moreover, since
\[
 v_j'=-(b^2+\lambda_j)\psi_j-bv_j,
\]
the product maps $L^2\times L^2\to L^1$ and $H^1\hookrightarrow L^\infty$ show that $v_j'$ depends locally $\mathcal{C}^1$ on the potential in $L^1$. It follows that $v_j$ depends locally $\mathcal{C}^1$ on the potential with values in $W^{1,1}$, including its endpoint traces. Hence $B_j^\pm$ are locally $\mathcal{C}^1$ and independent of the sign of the eigenfunction. In \eqref{Tfin}, the map $I_j$ is locally $\mathcal{C}^1$ with values in $H^2$, the denominator $D_s$ stays bounded away from zero, and $\partial_x\log D_s$ vanishes at the endpoints. The Sobolev product and composition rules therefore give the same local $\mathcal{C}^1$ dependence for $T_{j,s}$ on the periodic $H^{-1}$ potential.

Choose a smooth real cutoff $\theta_R(q)=\theta(\|q\|_{E_L}^2/R^2)$ that equals one when $\|q\|_{E_L}\le R$ and vanishes when $\|q\|_{E_L}\ge2R$, and apply the finite-dimensional identity to the restriction of $A\theta_R$ to $E_N$. The embedding $E_L\hookrightarrow H^{-1}(\mathbb T_{2L})$ is compact, so the $H^{-1}$-closures of bounded subsets of $E_L$ are compact. On these sets, $A$, $DA$, $V_j$, and $d_j$ are bounded, and the derivative of $\theta_R$ is bounded on $E_L$. Since $q_N\to q$ almost surely in $E_L$, continuity of the maps above and strong convergence of $P_N$ imply $V_{j,N}(q_N)\to V_j(q)$ in $L^2$. For each fixed $R$, dominated convergence thus yields the identity for $A\theta_R$ under $\mu_L$, including the contribution from differentiating the cutoff.

We now let $R\to\infty$. The two terms containing $\theta_R$ converge by the assumed integrability. For the term in which the derivative falls on the cutoff, the global Dirichlet form identity and the $L^2$-primitive estimate in Lemma~\ref{local} give, whenever $\lambda_j$ lies in the fixed energy interval,
\[
 \|\psi_j'\|_2^2\le C_L(1+|\lambda_j|+\|b\|_2^4), \quad
 \|V_j(q)\|_{E_L}\le C_L\|\psi_j\|_\infty\|\psi_j'\|_2
 \le C(1+\|q\|_{E_L})^m
\]
for some $m<\infty$, with constants allowed to depend on the energy interval and $L$. Here the primitive norm is bounded by the restricted $H^{-1}$ norm. Thus
\[
 |A(q)D\theta_R(q)[V_j(q)]|
 \le C \frac{1}{R}(1+\|q\|_{E_L})^m\one_{\{\|q\|_{E_L}\ge R\}}.
\]
Gaussian moment bounds on $E_L$ show that this term tends to zero in $L^1(\mu_L)$, completing the proof of \eqref{finiteibp} without any approximation of a nonlinear flow or any assumption that the Gaussian law is quasi-invariant.
\end{proof}

\subsection{The marked infinite-volume measure}
We construct the marked infinite-volume measure by first proving convergence of the spectral measures evaluated at a fixed spatial point. This convergence follows from strong resolvent convergence together with the local estimates in Lemma~\ref{local}.
\begin{lemma}\label{lem:point-measures}
For a typical potential, let $\lambda_{j,L}$ and $\psi_{j,L}$ be the normalized Dirichlet eigenpairs on $(-L,L)$, and let $\lambda$ and $\psi_\lambda$ denote the eigenvalues and normalized eigenfunctions of $L_q$. Set
\[
 \xi_{j,L}=\begin{pmatrix}\psi_{j,L}(0)\\ \psi_{j,L}'(0)\end{pmatrix},
  \quad
 \xi_\lambda=\begin{pmatrix}\psi_\lambda(0)\\ \psi_\lambda'(0)\end{pmatrix}.
\]
For every nonnegative $h\in \mathcal{C}_c(\R)$, the matrix-valued point spectral measures satisfy
\begin{equation}\label{directvague}
 \sum_j h(\lambda_{j,L})\xi_{j,L}\xi_{j,L}^{\top}
 \longrightarrow
 \sum_{\lambda\in\specp(L_q)}h(\lambda)\xi_\lambda\xi_\lambda^{\top}
\end{equation}
entrywise as $L\to\infty$.
\end{lemma}
\Needspace{5\baselineskip}
\begin{proof} 
We first denote by $L_{q,L}$ the Dirichlet restriction to $(-L,L)$ and by $P_L$ multiplication by the indicator of this interval. For a fixed typical potential, extend $L_{q,L}$ to $L^2(\R)$ by taking its direct sum with the zero operator on the complement, and call the resulting operator $A_L$. The compactly supported operator core in \cite{DL}*{Proposition 3.9} implies that $A_L\to L_q$ in the strong resolvent sense: if $u$ belongs to this core, then $(A_L-z)^{-1}(L_q-z)u=u$ for all sufficiently large $L$, and the vectors $(L_q-z)u$ form a dense set. The uniform nonreal resolvent bound completes the convergence argument. The continuous functional calculus consequently gives strong convergence $a(A_L)\to a(L_q)$ for every $a\in\mathcal{C}_0(\R)$. In particular, for $h\in\mathcal{C}_c(\R)$ with $h\ge0$, the bounded self-adjoint operators
\[
 S_L=P_L\sqrt{h}(A_L)P_L, \quad S=\sqrt{h}(L_q)
\]
converge strongly, since $P_L\to 1$ strongly.

We next show that the point-evaluation functionals also converge. On any fixed interval containing the origin, $u_L=S_Lf$ satisfies, uniformly for all sufficiently large $L$,
\[
 \|u_L\|_2+\|L_{q,L}u_L\|_{L^2(-L,L)}\le C_h\|f\|_2.
\]
The same estimate holds for $u=Sf$, and applying the local form estimate from Lemma~\ref{local} on nested intervals gives uniform local $H^1$ bounds for both $u_L$ and $v_L=u_L'-bu_L$, with bound $C_{q,h}\|f\|_2$; here $b$ is the common primitive on the interior interval. Since $v_L'=-L_{q,L}u_L-bu_L'$ and $u_L'=bu_L+v_L$, one-dimensional Sobolev embedding yields, for $|x|\le\frac12$,
\begin{align*}
 |u_L(x)-u_L(0)|&\le C_{q,h}|x|^{\frac12}\|f\|_2,\\
 |u_L'(x)-u_L'(0)|&\le C_{q,h}\bigl(|x|^{\frac12}+|b(x)-b(0)|\bigr)\|f\|_2.
\end{align*}
The same estimates hold with $u_L$ replaced by $Sf$; since this is a deterministic argument for each fixed potential, no uniformity with respect to the potential is required.

Finally, choose a nonnegative $\eta\in\mathcal{C}_c^\infty((-1,1))$ with integral one and set $\eta_\epsilon(x)=\frac{1}{\epsilon}\eta\left(\frac{x}{\epsilon}\right)$. The maps $f\mapsto(S_Lf)(0)$ and $f\mapsto(S_Lf)'(0)$ are bounded linear functionals on $L^2(\R)$. Their differences from
\[
 f\longmapsto \int_{\R}\eta_\epsilon(x)(S_Lf)(x)\,\dd x,
  \quad
 f\longmapsto-\int_{\R}\eta_\epsilon'(x)(S_Lf)(x)\,\dd x,
\]
respectively, have operator norms at most $C_{q,h}(\epsilon^{\frac12}+\sup_{|x|\le\epsilon}|b(x)-b(0)|)$, uniformly for large $L$. For fixed $\epsilon$, the two averaged functionals converge in operator norm to their counterparts defined using $S$, because their representing vectors are $S_L\eta_\epsilon$ and $-S_L\eta_\epsilon'$, and $S_L\to S$ strongly. Taking $L\to\infty$ and then $\epsilon\downarrow0$ therefore gives operator-norm convergence of the point-evaluation and derivative-evaluation functionals, as well as of every real linear combination. Parseval's identity on the corresponding spectral subspaces identifies the squared norms of the point-evaluation and derivative-evaluation functionals as
\[
 \sum_j h(\lambda_{j,L})\psi_{j,L}(0)^2,
  \quad
 \sum_j h(\lambda_{j,L})\psi_{j,L}'(0)^2,
\]
respectively. The same identities hold for $S$ and the infinite-volume eigenfunctions. Polarization gives convergence of the off-diagonal entry, because the preceding argument applies to every real linear combination of the two evaluation functionals. This proves \eqref{directvague}. Taking differences of nonnegative continuous, compactly supported test functions extends the convergence to all real continuous, compactly supported tests on the deterministic full-measure set where the core and pure point properties hold. It also shows that the matrix spectral measure is a Borel kernel in the potential: the finite-volume spectral measures are measurable by continuity of the form resolvent, and the limiting kernel is determined by a countable family of tests together with the point-evaluation approximation above.
\end{proof}

We now introduce the marked space of pairs $(q,\lambda)$ satisfying $\lambda\in\specp(L_q)\cap\Delta$, for a fixed compact interval $\Delta\Subset(0,\infty)$, and equip it with the measure
\begin{equation}\label{marked}
 \dd\whmu_\Delta(q,\lambda)=\dd\mu(q)\sum_{\lambda_j(q)\in\Delta}\delta_{\lambda_j(q)}(\dd\lambda).
\end{equation}
Define $w_\lambda=\psi_\lambda(0)^2+\psi_\lambda'(0)^2$. Uniqueness for the initial-value problem \eqref{ode} implies $w_\lambda>0$, while Lemma~\ref{local} shows that weighting the marked measure by $w_\lambda$ gives a finite measure. Thus $\widehat\mu_\Delta$ is $\sigma$-finite.

Measurability follows from Lemma~\ref{lem:point-measures}, which provides a Borel matrix-valued spectral kernel whose trace $\vartheta_q$ is purely atomic. The eigenvalue set is the Borel subset $\{(q,\lambda):\vartheta_q(\{\lambda\})>0\}$, because each singleton mass is the limit of the masses of $[\lambda-1/m,\lambda+1/m]$. Since its sections are countable, the Lusin--Novikov theorem provides a measurable enumeration. At each atom, the matrix mass $\xi\xi^\top$ determines $\xi=(\psi_\lambda(0),\psi_\lambda'(0))^\top$ up to sign; choosing the representative whose first nonzero component is positive gives a Borel selection. Because $b(0)=0$, this vector is the initial datum for \eqref{ode}, and continuous dependence of the fundamental matrix on $b$ and $\lambda$ yields a Borel normalized eigenfunction modulo sign.

\begin{lemma}\label{compact}
Fix a nonnegative $h\in\mathcal{C}_c^\infty((0,\infty))$. Let $\nu_{h,L}$ be the finite measure on triples $(q,\lambda,[\psi])$ obtained from the Dirichlet restrictions of a full-line sample by assigning to each zero-extended normalized eigenfunction the weight $h(\lambda)w_{\lambda,L}$, where $[\psi]$ denotes the equivalence class modulo sign. Define $\nu_h$ analogously using the infinite-volume eigenfunctions. We claim that
\begin{equation}\label{weakmark}
 \nu_{h,L}\rightharpoonup\nu_h
\end{equation}
in the topology of local uniform convergence of the centered primitive of $q$, convergence of $\lambda$, and strong $L^2(\R)$ convergence of $[\psi]$. Along this convergence the values of the eigenfunction and its derivative at each fixed interior point converge modulo sign. In addition, with $B_{\lambda,L}=|\psi_{\lambda,L}^\prime(-L)|^2+|\psi_{\lambda,L}^\prime(L)|^2$, we have $B_{\lambda,L}\to0$ in $\nu_{h,L}$-measure.
\end{lemma}
\begin{proof}
Choose a compact energy interval $\Delta$ whose interior contains $\supp h$, and define
\[
 r_{\lambda,L}(x)^2=\psi_{\lambda,L}(x)^2+\psi_{\lambda,L}'(x)^2.
\]
The Lyapunov exponent is continuous and strictly positive on $\Delta$. Choose $0<c<\min_{\lambda\in\Delta}\gamma_\lambda$; we will show that there exists $p>0$ such that
\begin{equation}\label{DLmoment}
 \sup_{L\ge2}\E\sum_{\lambda\in\Delta}
 w_{\lambda,L}C_{\lambda,L}^{p}<\infty,
 \quad
 C_{\lambda,L}=\sup_{|x|\le L}
 \frac{r_{\lambda,L}(x)}{r_{\lambda,L}(0)}e^{c|x|}.
\end{equation}

Choose $\ell>t_0$, where $t_0$ is the bridge-terminal time appearing in \cite{DLcross}*{Lemma 7.3}, and let $C_{\lambda,L}^{\mathrm{int}}$ denote the supremum in \eqref{DLmoment} restricted to $|x|\le L-\ell$. We apply the diffusion-bridge estimate for the weighted eigenfunction sum from the proof of \cite{DL}*{Proposition 4.2, (28)}, taking $A=2(L-\ell)$ on the interval of length $2L$. In the reversed bridge, the observation interval ends at time $L-\ell$, leaving a terminal segment of length $\ell$. Choosing the error exponent in (28) below $\min_{\lambda\in\Delta}\gamma_\lambda-c$ gives
\[
 \sup_{L\ge L_0}\E\sum_{\lambda\in\Delta}
 w_{\lambda,L}(C_{\lambda,L}^{\mathrm{int}})^{p_1}<\infty
\]
for some $p_1>0$ and sufficiently large $L_0\ge 2\ell$.

On each of the two boundary strips, joining $x_\pm=\pm(L-\ell)$ to the corresponding endpoint $\pm L$, we use the centered primitive $b-b(x_\pm)$ in \eqref{ode}. The initial vector at $x_\pm$ is $(\psi_{\lambda,L},\psi_{\lambda,L}')(x_\pm)$. If $B_L^*$ denotes the larger of the two suprema of $|b-b(x_\pm)|$ over these strips, then the coefficient matrix in \eqref{ode} is bounded by $C_\Delta(1+(B_L^*)^2)$. Gronwall's inequality, together with $u'=bu+v$, consequently yields
\[
 C_{\lambda,L}\le C e^{c\ell}F_L C_{\lambda,L}^{\mathrm{int}},
  \quad
 F_L=(1+B_L^*)\exp\bigl(C_\Delta\ell(1+(B_L^*)^2)\bigr).
\]
Gaussian tail bounds for Brownian suprema on intervals of length $\ell$ imply $\sup_{L\ge L_0}\E F_L^{p_0}<\infty$ for some $p_0>0$. Set $S_L=\sum_{\lambda\in\Delta}w_{\lambda,L}$; by \eqref{locmom}, these random variables have uniformly bounded moments of every finite order. Thus, whenever $2p\le p_1$ and $4p\le p_0$, Cauchy--Schwarz gives
\[
 \E\sum_{\lambda\in\Delta}w_{\lambda,L}C_{\lambda,L}^p
 \le C\left(\E\sum_{\lambda\in\Delta}w_{\lambda,L}
 (C_{\lambda,L}^{\mathrm{int}})^{2p}\right)^{1/2}
 \bigl(\E S_L^2\bigr)^{1/4}
 \bigl(\E F_L^{4p}\bigr)^{1/4}.
\]
For $2\le L<L_0$, we instead apply \eqref{ode} from the origin and use $\sup_{[-L_0,L_0]}|b|$; the same Gaussian tail estimate and Cauchy--Schwarz argument give the required uniform bound after decreasing $p$ if necessary. This proves \eqref{DLmoment}, including the endpoint regions. The corresponding estimate on the line follows from \cite{DL}*{Proposition 4.2}, since the square-integrable solution is unique up to multiplication by a scalar.

In particular,
\[
 \int_{|x|>R}\psi_{\lambda,L}(x)^2\,\dd x
 \le \min\left(1,Cw_{\lambda,L}C_{\lambda,L}^2e^{-2cR}\right).
\]
Choose $0<\theta<\min(1,p/4)$. Since $\min(1,A)\le A^\theta$, Cauchy--Schwarz gives
\begin{align*}
 &\E\sum_{\lambda\in\Delta}w_{\lambda,L}
 \int_{|x|>R}\psi_{\lambda,L}(x)^2\,\dd x\\
 & \quad \le Ce^{-2c\theta R}
 \left(\E\sum_{\lambda\in\Delta}
 w_{\lambda,L}C_{\lambda,L}^{4\theta}\right)^{1/2}
 \left(\E\sum_{\lambda\in\Delta}
 w_{\lambda,L}^{1+2\theta}\right)^{1/2}\\
&\quad  \le Ce^{-2c\theta R},
\end{align*}
uniformly in $L$, and the same estimate holds for the infinite-volume measure.

The tail estimates above, combined with the local form bounds, imply tightness of the marked triples. The primitive coordinate is tight because its marginal density is bounded by $\|h\|_\infty S_L$, and $S_L$ is uniformly bounded in $L^2(\mu)$. Given $\varepsilon>0$, first choose a compact set of primitives carrying all but $\varepsilon/2$ of each measure $\nu_{h,L}$, and then choose radii $R_m\to\infty$ so that the tail estimate and Markov's inequality ensure that the eigenfunction tails are at most $2^{-m}$ outside a set of measure at most $\varepsilon/2$. On the resulting compact set of primitives, \eqref{cacc} gives uniform local $H^1$ bounds. Rellich compactness on bounded intervals, together with the simultaneous tail bounds, then yields compactness in strong $L^2(\R)$ modulo sign. In fact, the unit sphere modulo the identification $u\sim-u$ is Polish for the metric
\[
 d([u],[v])=\min\{\|u-v\|_2,\|u+v\|_2\}.
\]
The same local form estimate applies to zero extensions across a Dirichlet endpoint, because $\eta^2u$ remains an admissible Dirichlet test and produces no boundary term. The family of marked triples is therefore tight in the stated topology, and strong $L^2$ convergence ensures that every limiting eigenfunction retains its normalization.

We next record the local convergence of the eigenfunctions and their derivatives. Write the solution of \eqref{ode} as
\[
 u(x)=e_1^\top M_b(x,\lambda)\xi,
  \quad \xi=(u(0),v(0))^\top,
\]
where $M_b$ is the fundamental matrix initialized at zero. On any nontrivial compact interval containing the origin, the Gram matrix
\[
 \int M_b(x,\lambda)^\top e_1e_1^\top M_b(x,\lambda)\,\dd x
\]
is positive definite, since a solution vanishing throughout the interval must have zero initial vector. Convergence of the primitives and energies gives uniform convergence of the fundamental matrices and hence a uniform positive lower bound for these Gram matrices. It follows that the local $L^2$ norms control the initial vectors, and that their limits are uniquely determined, up to sign, by the local $L^2$ limit. The relation $u'=bu+v$ then gives local $\mathcal{C}^1$ convergence and, in particular, $w_{\lambda,L}\to w_\lambda>0$.

It remains to identify the limiting measure. Lemma~\ref{lem:point-measures} determines its marginal on $(q,\lambda)$ through the almost-sure vague convergence of the traces of the matrix-valued spectral measures. If $F(q,\lambda)$ is bounded and continuous, then the primitive $q$ is the same full-line sample for every $L$, and $h(\lambda)F(q,\lambda)$ is continuous with compact support in the energy variable. The corresponding finite-volume integrals therefore converge almost surely and are bounded by $\|F\|_\infty\|h\|_\infty S_L$; the uniform $L^2$ bound on $S_L$ yields convergence of expectations. To identify the eigenfunction mark, realize a convergent subsequence of the normalized finite measures on a common probability space. Along almost-surely convergent triples, choose signs so that the eigenfunctions converge strongly in $L^2$. The local form bound gives weak $H^1$ convergence on compact intervals, allowing the eigenvalue equation to pass to the limit. The limiting function has norm one, belongs to the domain of the limit-point operator, and is uniquely determined modulo sign by simplicity. This identifies the conditional mark and proves \eqref{weakmark}.

Finally, the estimate \eqref{DLmoment} implies
\[
 B_{\lambda,L}\le2w_{\lambda,L}C_{\lambda,L}^2e^{-2cL}.
\]
Applying Markov's inequality with the same exponent $\theta$ and using the preceding Cauchy--Schwarz estimate yields
\begin{equation}\label{endtail}
 \nu_{h,L}\{B_{\lambda,L}>\varepsilon\}
 \le C_{\varepsilon,h}e^{-2c\theta L}.
\end{equation}
Consequently, the endpoint derivatives converge to zero in $\nu_{h,L}$-measure; this conclusion does not require any positive moment of an exponential of $B_{\lambda,L}$.
\end{proof}

\begin{proposition}\label{markedinv}
For every $s\in\R$, the transformation $\widehat T_s(q,\lambda)=(T_{\lambda,s}q,\lambda)$ preserves the marked measure, in the sense that
\begin{equation}\label{measureinv}
 (\widehat T_s)_*\whmu_\Delta=\whmu_\Delta.
\end{equation}
\end{proposition}
\begin{proof}
Fix a nonnegative $h\in\mathcal{C}_c^\infty((0,\infty))$ with support contained in a compact interval $\Delta_0\Subset(0,\infty)$. We work throughout on the energy range of $h$, rather than selecting a particular eigenvalue of the line operator. Set $I_0=(-1,1)$ and define
\[
 m_{j,L}(q)=\int_{I_0}\psi_{j,L}(x)^2\,\dd x,
  \quad
 m_\lambda(q)=\int_{I_0}\psi_\lambda(x)^2\,\dd x.
\]
For $L>2$, uniqueness for the eigenfunction equation ensures that both weights are strictly positive. Let $\eta_{h,L}$ and $\eta_h$ be the finite measures on the triples from Lemma~\ref{compact} obtained by assigning the respective weights $h(\lambda)m_{j,L}$ and $h(\lambda)m_\lambda$ to each mark; their total masses are bounded by \eqref{locmom}. Denote by $\widehat T_s^L$ the finite-interval transformation, with the energy coordinate unchanged, and extend its transformed potential to the line by leaving $q$ fixed outside $I_L$. This extension creates no boundary distribution because $\partial_x\log D_s$ vanishes at both endpoints.

\textit{Step 1. Finite-volume integration by parts with a cutoff.} We suppress the subscript $L$ on the eigenfunctions in this step. Choose $\chi\in\mathcal{C}^\infty([0,\infty))$ with $0\le\chi\le1$, $\chi=1$ on $[0,1]$, and $\chi=0$ on $[2,\infty)$, and consider a bounded smooth cylinder test
\[
 F(q,\lambda)=f(\ip q{f_1},\ldots,\ip q{f_n},\lambda), \quad
 f\in \mathcal{C}_b^1(\R^{n+1}),\quad f_i\in \mathcal{C}_c^\infty(\R;\R).
\]
We take $L$ large enough to contain the supports of all spatial tests, so that the relevant integrals under the full-line white-noise law agree with those under $\mu_L$. Define
\begin{equation}\label{cutoffA}
 A_{j,s}(q)=h(\lambda_j)F(T_{j,s}q,\lambda_j)
 m_j(T_{j,s}q)\chi(B_j(T_{j,s}q)).
\end{equation}
By Proposition~\ref{finite}, $A_{j,s}$ is locally $\mathcal{C}^1$ as a function of the periodic $H^{-1}$ potential. It is bounded and vanishes whenever the eigenvalue lies outside the support of $h$.

By \eqref{newpsi}, writing $\rho_s=\psi_{j,s}^2$ and
 $I_s(x)=\int_{-L}^x\rho_s(y)\,\dd y$, we have
\[
 \partial_s\rho_s=(1-2I_s)\rho_s,
  \quad e^{-|s|}\rho_0\le\rho_s\le e^{|s|}\rho_0.
\]
Consequently, $|\partial_sm_j(T_{j,s}q)|\le m_j(T_{j,s}q)$, which gives
\begin{equation}\label{massratio}
 e^{-|s|}\le
 \frac{m_j(T_{j,s}q)}{m_j(q)}
 \le e^{|s|}.
\end{equation}
The same mass ratio bound holds on the line. At the endpoints, \eqref{newpsi} yields
\[
 B_j^-(T_{j,s}q)=e^s B_j^-(q), \quad B_j^+(T_{j,s}q)=e^{-s} B_j^+(q).
\]
Thus
\begin{equation}\label{Bcomp}
 e^{-|s|}B_j(q)\le B_j(T_{j,s}q)\le e^{|s|}B_j(q), \quad
 |\partial_s B_j(T_{j,s}q)|\le B_j(T_{j,s}q).
\end{equation}
It follows that $|\partial_s\chi(B_j(T_{j,s}q))|\le2\|\chi'\|_\infty$. In addition,
\[
 |\partial_s F(T_{j,s}q,\lambda_j)|
 \le 2\sum_{i=1}^n\|\partial_i f\|_\infty\|f_i'\|_\infty
\]
by normalization of the eigenfunction and the invariance of $\lambda_j$. Thus, for every $S>0$ and all $|s|\le S$, we have
\begin{equation}\label{Abound}
 |A_{j,s}|+|\partial_s A_{j,s}|\le C_{F,S}h(\lambda_j)m_j(q).
\end{equation}
The group property gives $D A_{j,s}(q)[V_j(q)]=\partial_s A_{j,s}(q)$. On the support of $A_{j,s}$, \eqref{Bcomp} implies $B_j(q)\le 2e^S$. Since $|d_j(q)|\le2B_j(q)$, we obtain
\begin{equation}\label{Berr}
 |A_{j,s}(q)d_j(q)|\le C_{F,S}h(\lambda_j)m_j(q)\min(1,B_j(q)).
\end{equation}
The estimates above verify the integrability hypotheses of Proposition~\ref{finite}, so \eqref{finiteibp} yields
\[
 \frac{\dd}{\dd s}\int A_{j,s}\dd\mu_L=-\int A_{j,s}d_j\dd\mu_L.
\]
Integrating from $0$ to $s$ and summing over $j$, we may interchange the sum with the time and Gaussian integrals by \eqref{Abound}--\eqref{Berr} and the finite expected local spectral mass in \eqref{locmom}. We therefore obtain
\begin{equation}\label{cutofferr}
\begin{aligned}
 \left|\E\sum_j A_{j,s}-\E\sum_j A_{j,0}\right|
 &\le C_{F,S}|s|
 \int\min(1,B_{j,L})\,\dd\eta_{h,L}.
\end{aligned}
\end{equation}

\textit{Step 2. Removal of the endpoint error.}
Lemma~\ref{compact} shows that $B_{j,L}\to0$ in $\nu_{h,L}$-measure. We transfer this convergence to $\eta_{h,L}$ by exploiting the centered primitive $b(0)=0$. On the event $E_M=\{\sup_{I_0}|b|\le M\}$, the fundamental matrix for \eqref{ode} is bounded uniformly over $\lambda\in\Delta_0$ on both sides of the origin. Consequently,
\begin{equation}\label{weightcomp}
 m_{j,L}\le C_{M,\Delta_0}w_{j,L}\quad\text{on }E_M.
\end{equation}
The same estimate holds in infinite volume. The local estimates, followed by Cauchy--Schwarz, give
\begin{equation}\label{primitivecut}
 \sup_{L>2}\eta_{h,L}(E_M^c)+\eta_h(E_M^c)\le C_h\mu(E_M^c)^{\frac12}\longrightarrow0
  \quad(M\to\infty).
\end{equation}
For any $\epsilon>0$ we have
\[
 \eta_{h,L}\{B_{j,L}>\epsilon\}\le C_{M,\Delta_0}\nu_{h,L}\{B_{j,L}>\epsilon\}+\eta_{h,L}(E_M^c).
\]
Taking $L\to\infty$ first and then $M\to\infty$ proves that $B_{j,L}$ converges to zero in $\eta_{h,L}$-measure. Since the total masses of these measures are uniformly bounded, it follows that
\begin{equation}\label{boundaryzero}
 \int\min(1,B_{j,L})\,\dd\eta_{h,L}\longrightarrow0.
\end{equation}

\textit{Step 3. Convergence of the locally weighted marked measures.}
By construction, the two measures satisfy
 $\dd\eta_{h,L}=\frac{m_{j,L}}{w_{j,L}}\,\dd\nu_{h,L}$,
 and the corresponding line identity. Along the converging marked triples of Lemma \ref{compact}, $m_{j,L}\to m_\lambda$ by strong $L^2$ convergence and $w_{j,L}\to w_\lambda>0$ by local $\mathcal{C}^1$ convergence. To pass this ratio to the limit, multiply it first by a continuous cutoff of $\sup_{I_0}|b|$ that equals one on $E_M$ and vanishes outside $E_{2M}$. The resulting ratio is uniformly bounded by \eqref{weightcomp}. Under a Skorokhod realization of the weak convergence of the normalized finite measures from Lemma~\ref{compact}, these cutoff ratios converge almost surely. Dominated convergence, together with convergence of the total masses, then gives convergence against bounded continuous tests. Estimate \eqref{primitivecut} permits removal of the cutoff on both sides. If the limiting total mass of $\nu_{h,L}$ is zero, the same estimates show that the limiting mass of $\eta_{h,L}$ is also zero. Thus, in every case,
\begin{equation}\label{weakmass}
 \eta_{h,L}\rightharpoonup\eta_h
\end{equation}
in the triple topology of Lemma \ref{compact}.

\textit{Step 4. Passage to the line transformation.}
Estimates \eqref{cutofferr} and \eqref{boundaryzero} show that the difference between the integrals of $A_{j,s}$ and $A_{j,0}$ tends to zero. Moreover, \eqref{Bcomp} and \eqref{massratio} imply that replacing $\chi(B_{j,L}(T_{j,s}q))$ by one in the first term incurs an error bounded by
\[
 C_{F,s}\eta_{h,L}\{B_{j,L}>e^{-|s|}\}\longrightarrow0.
\]
The same bound applies to the second term with $s=0$. We thus obtain
\begin{equation}\label{approxmeasure}
\begin{aligned}
 &\int F(\widehat T_s^L(q,\lambda))
 \frac{m_{j,L}(T_{j,s}q)}{m_{j,L}(q)}
 \,\dd\eta_{h,L} -\int F(q,\lambda)\,\dd\eta_{h,L}
 \longrightarrow0.
\end{aligned}
\end{equation}
We now pass to the limit using the joint convergence of the normalized eigenfunctions. For real-valued normalized functions $u,v$,
\[
 \|u^2-v^2\|_1\le2\min(\|u-v\|_2,\|u+v\|_2).
\]
Consequently the cumulative integrals $I_{j,L}$ of the zero-extended squared eigenfunctions converge uniformly on the line to $I_\lambda$. The functions
\[
 r_{s,L}=\frac{(e^s-1)\psi_{j,L}^2}
 {1+(e^s-1)I_{j,L}}
\]
converge in $L^1$ to the corresponding $r_s$, and the transformed eigenfunctions given by \eqref{newpsi} converge in $L^2$ modulo sign. In particular $T_{j,s}^Lq=q-2\partial_xr_{s,L}$ converges in distributions locally, and the ratio in \eqref{approxmeasure} converges to $\frac{m_\lambda(T_{\lambda,s}q)}{m_\lambda(q)}$. The latter has the uniform bound \eqref{massratio}. The transformed potential has the continuous centered primitive $b-2r_s+2r_s(0)$ by the local regularity of the eigenfunction, and hence defines a Borel map on the marked space even before we know that its image is a typical white-noise potential. Using \eqref{weakmass}, or equivalently a Skorokhod representation followed by bounded convergence, we may pass to the limit in \eqref{approxmeasure} and obtain
\begin{equation}\label{weightedid}
\begin{aligned}
 \int F(\widehat T_s(q,\lambda))
 \frac{m_\lambda(T_{\lambda,s}q)}{m_\lambda(q)}
 \,\dd\eta_h
 =\int F(q,\lambda)\,\dd\eta_h.
\end{aligned}
\end{equation}
A countable separating family of distributional pairings generates the Borel $\sigma$-field of continuous centered primitives, so cylinder tests determine finite measures on $(q,\lambda)$. It follows that \eqref{weightedid} holds for every nonnegative Borel test. Since the weight ratio is strictly positive, the image measure is supported on typical potentials carrying the marked eigenvalue. Simplicity then identifies the transformed eigenfunction with the normalized eigenfunction of the image potential, so the numerator in the ratio is precisely its local marked mass.

\textit{Step 5. Removal of the local-mass weight.}
Choose $h$ to be strictly positive on a neighborhood of the prescribed compact interval $\Delta$. Since the transformation leaves the energy coordinate fixed, we may use in \eqref{weightedid} a nonnegative test of the form $G(q,\lambda)/(h(\lambda)m_\lambda(q))$ on $\{h>0\}$, with increasing bounded truncations and value zero outside this set. The positivity of $m_\lambda$ and the definition of $\eta_h$ then cancel the weights. Taking $G$ supported in the energy interval $\Delta$ gives exactly \eqref{measureinv}. The inverse transformation is $\widehat T_{-s}$ by \eqref{newpsi}; in particular, $\mu$-null sets pull back to $\widehat\mu_\Delta$-null sets both under $\widehat T_s$ and under its inverse. 
\end{proof}

\begin{remark}
Because $\widehat\mu_\Delta$ is $\sigma$-finite rather than a probability measure, the invariance in \eqref{measureinv} does not imply that the map $q\mapsto T_{\lambda(q),s}q$ preserves $\mu$ for an arbitrary measurable selection $\lambda(q)\in\sigma_{\mathrm p}(L_q)\cap\Delta$.
\end{remark}

\section{Ergodicity of the positive-energy deformations}\label{sec:erg}
\subsection{Integration by parts in the marked space}
For each positive eigenvalue $\lambda$, define $V_\lambda(q)=-2\partial_x\rho_\lambda$. Given a real-valued $h\in\mathcal{C}_c^\infty((0,\infty))$, set
\[
 V_h(q)=-2\partial_x\int_{(0,\infty)}h(\lambda)\rho(x,\dd\lambda).
\]
We call $G$ a smooth bounded cylinder function if $G(q)=g(\langle q,f_1\rangle,\ldots,\langle q,f_m\rangle)$, where each $f_i$ is real-valued, smooth, and compactly supported, and $g\in\mathcal{C}_b^1(\R^m)$. For a distributional direction $v$, its directional derivative is $D_vG=\sum_i(\partial_i g)\langle v,f_i\rangle$.

\begin{lemma} \label{ibp}
If $H\in L^\infty(\mu)$ and $H(T_{\lambda,s}q)=H(q)$ for $\whmu_\Delta$-almost every mark, all compact $\Delta\Subset(0,\infty)$ and all rational $s$, then
\begin{equation}\label{ibpgoal}
 \int H(q)D_{V_h}G(q)\,\dd\mu(q)=0
\end{equation}
for every $h$ and $G$ as above.
\end{lemma}
\begin{proof}
Let $\chi_R$ be the cutoff from Proposition~\ref{escape} and define
\[
 m_R(q,\lambda)=\int_{\R}\chi_R(x)\rho_\lambda(x)\,\dd x.
\]
The marked-measure invariance \eqref{measureinv}, together with the assumed invariance of $H$, implies that the integral of $HGm_Rh$ is unchanged under every rational deformation parameter $s$. Differentiating the eigenfunction formula \eqref{newpsi} gives
\[
 \left.\partial_s\rho_{\lambda,s}\right|_{s=0}
 =(1-2I_\lambda)\rho_\lambda,
  \quad
 e^{-|s|}\rho_\lambda\le\rho_{\lambda,s}
 \le e^{|s|}\rho_\lambda.
\]
Moreover,
\[
 |D_{V_\lambda}G|
 \le C_G\int_{J_G}\rho_\lambda(x)\,\dd x,
  \quad
 |D_{V_\lambda}m_R|\le m_R.
\]
The local spectral-mass estimate \eqref{locmom} provides an integrable dominating function, which justifies differentiation along rational values of $s$ tending to zero. We obtain
\begin{equation}\label{ibpR}
 0=\E\left[H\sum_\lambda h(\lambda)m_R D_{V_\lambda}G\right]
 +\E\left[HG\sum_\lambda h(\lambda)D_{V_\lambda}m_R\right].
\end{equation}

The second term in \eqref{ibpR} is the boundary contribution. Since $I_\lambda'=\rho_\lambda$, we can write
\[
 D_{V_\lambda}m_R
 =-\int_{\R}\chi_R'(x)
 I_\lambda(x)(1-I_\lambda(x))\,\dd x.
\]
Set
\[
 B_h(x)=\sum_\lambda h(\lambda)
 I_\lambda(x)(1-I_\lambda(x)).
\]
The infinite-volume version of the localization estimate, obtained by the small-power argument in Lemma~\ref{compact}, gives
\begin{equation}\label{overlap}
 \E\left[\sum_{\lambda\in\supp h}\rho_\lambda(0)
 \int_{|y|>R}\rho_\lambda(y)\,\dd y\right]
 \le Ce^{-c'R}.
\end{equation}
Writing
\[
 I_\lambda(0)(1-I_\lambda(0))
 =\int_{y<0<z}\rho_\lambda(y)\rho_\lambda(z)
 \,\dd y\,\dd z,
\]
and using spatial stationarity, we find
\[
 \E|B_h(0)|
 \le\|h\|_\infty\int_0^\infty r\,
 \E\left[\sum_{\lambda\in\supp h}
 \rho_\lambda(0)\rho_\lambda(r)\right]\,\dd r<\infty.
\]
For each fixed difference $r=z-y>0$, the admissible values of $y$ form an interval of length $r$. Tonelli's theorem therefore reduces the last integral to the tail estimate in \eqref{overlap}, proving that $B_h(0)\in L^1(\mu)$.

By covariance of spectral measures under translations,
\[
 B_h(x;q)=B_h(0;\tau_xq),
  \quad (\tau_xq)(y)=q(x+y).
\]
Spatial mixing of white noise, established in the introduction, and the spatial ergodic theorem imply
\[
 \int_{\R}\chi_R'(x)B_h(x;q)\,\dd x
 =\int_{\R}\chi'(y)B_h(0;\tau_{Ry}q)\,\dd y
 \longrightarrow0
 \quad\text{in }L^1(\mu).
\]
To justify the limit, approximate $\chi'$ uniformly on its compact support by step functions and apply the $L^1$ ergodic theorem on the corresponding dilated intervals. The limit is $\E B_h(0)\int_{\R}\chi'(y)\,\dd y=0$, while the approximation error is bounded by the $L^1$ error of the weight multiplied by $\E|B_h(0)|$.

The second term in \eqref{ibpR} consequently vanishes as $R\to\infty$. In the first term, $m_R\to1$ pointwise and $0\le m_R\le1$; dominated convergence, again using the local spectral-mass estimate, therefore yields \eqref{ibpgoal}.
\end{proof}

\subsection{Reconstruction from positive energies}
\begin{lemma} \label{reconstruct}
There exist real $h_n\in \mathcal{C}_c^\infty((0,\infty))$ such that for each member of any fixed countable set of real spatial test functions $f\in \mathcal{C}_c^\infty(\R)$,
\begin{equation}\label{reconstructdir}
 \ip{V_{h_n}}f\longrightarrow\ip{q_x}f \quad\text{in }L^1(\mu).
\end{equation}
For any finite set of tests one may choose a sequence directly for that set.
\end{lemma}
\begin{proof}
We begin with the density-of-states identity proved in Section 5.3, equation (36), of \cite{DL}:
\begin{equation}\label{dos}
 \E\left[\int_J\rho(x,\dd\lambda)\,\dd x\right]
 =|J|n(\lambda)\,\dd\lambda,
\end{equation}
where $n=N'$ and
\[
 N(\lambda)=\left(\sqrt{2\pi}\int_0^\infty
 v^{-\frac12}e^{-2\lambda v-v^3/6}\,\dd v\right)^{-1}.
\]
The function $N$ was computed by Halperin \cite{Halperin} and established in the present normalization by Fukushima and Nakao \cite{FN}*{(3.6)--(3.8)}. For $\lambda\ge0$, restricting the integral to $0<v<(1+\lambda)^{-1}$ gives $N(\lambda)=O(\sqrt{1+\lambda})$. For $\lambda=-A$ with $A\ge1$, restricting it to $[\sqrt A,2\sqrt A]$ yields $N(\lambda)\le Ce^{-cA^{3/2}}$ after the polynomial prefactor is absorbed into the exponential. Since $n=N'\ge0$, integration by parts on finite intervals and monotone convergence give
\begin{equation}\label{dosmom}
 \int_{-\infty}^0(1+|\lambda|)n(\lambda)\,\dd\lambda
 +\int_0^\infty\frac{n(\lambda)}{1+\lambda}\,\dd\lambda<\infty.
\end{equation}

The estimates in \eqref{dosmom} yield an unsubtracted spectral representation for the diagonal resolvent. Indeed, for every compactly supported spatial test $f$, the pairing
\[
 \int_{\R}f(x)\left(\int_{\R}
 \frac{1}{\lambda-z}\rho(x,\dd\lambda)\right)\dd x
\]
converges absolutely almost surely and in $L^1(\mu)$, because the corresponding weighted absolute mass with weight $(1+|\lambda|)^{-1}$ is finite by \eqref{dosmom}. The spectral integral is analytic in the upper half-plane, since the integrand is dominated uniformly on compact subsets of the spectral parameter domain. By \eqref{imag}, its imaginary part agrees with that of $\int f(x)g_z(x)\,\dd x$, so the difference between the two pairings is a real constant depending on $q$ and $f$. Along the conjugate admissible dyadic ray $z=-\bar k^2$, Proposition 5.4 of \cite{KMV} shows that the Green-function pairing tends to zero in $L^1(\mu)$, while \eqref{dosmom} and
\[
 |\lambda+\bar k^2|^{-1}
 \le C(1+|\lambda|)^{-1}
\]
give the same limit for the spectral integral. The two limits therefore force this constant to vanish. By conjugation and linearity, we obtain the locally tested identity
\begin{equation}\label{gfull}
 g_z(x)=\int_{\R}\frac{1}{\lambda-z}
 \rho(x,\dd\lambda).
\end{equation}

The classical high-energy expansion of the diagonal resolvent for smooth potentials was developed by Gel'fand and Dikii \cite{GD}. In the white-noise setting, define
\[
 Q_k=4k^3\left(\frac{1}{2k}-g_{-k^2}\right).
\]
The expansion \eqref{born}, based on the estimates in \cite{KMV}*{(7.12)--(7.13)}, gives $Q_k=M_kq-4k^3r_k$, and the remainder is $O_J(|k|^{-1})$ in $L^2(\mu;L^2(J))$ for each compact interval $J$. If $f$ is a compactly supported smooth function, the white-noise isometry and the fact that the multiplier of $M_k$ is even yield
\[
 \E\bigl|\ip{M_kq-q}{f}\bigr|^2
 =\|(M_k-1)f\|_2^2\longrightarrow0.
\]
The multiplier is uniformly bounded and converges pointwise to one along the dyadic ray. It follows that $Q_k\to q$ in the locally tested $L^1(\mu)$ topology. Applying \eqref{gfull} at the two scales $k$ and $2k$ then gives
\begin{equation}\label{recon}
\begin{aligned}
 2Q_k-Q_{2k}
 &=-4k^2+\int_{\R}W_k(\lambda)\rho(x,\dd\lambda),\\
 W_k(\lambda)
 &=\frac{24k^3\lambda}
 { (\lambda+k^2)(\lambda+4k^2)}.
\end{aligned}
\end{equation}
Along the chosen complex ray, the two denominators are bounded below by constant multiples of $|\lambda|+|k|^2$ and $|\lambda|+4|k|^2$, respectively. Consequently, for $\lambda\le0$,
\[
 |W_k(\lambda)|\le C\frac{|\lambda|}{|k|},
\]
so the negative-energy contribution tends to zero in locally tested $L^1(\mu)$ by \eqref{dosmom}. For each fixed $k$, the positive-energy weight is bounded by $C_k(1+\lambda)^{-1}$, so its spectral integral is locally integrable in expectation. Define $h_k=-\frac12\Re W_k$ on $(0,\infty)$. The density-of-states identity then gives, for every $h\in\mathcal{C}_c^\infty((0,\infty))$,
\[
 \E\left[|\langle V_h-V_{h_k},f\rangle|\right]
 \le2\|f'\|_{L^1(\R)}
 \int_0^\infty|h(\lambda)-h_k(\lambda)|
 n(\lambda)\,\dd\lambda.
\]
Here $V_{h_k}$ is defined by the locally integrable positive-energy spectral sum, and smooth compactly supported functions are dense in the weighted $L^1$ space appearing on the right-hand side. Pairing the real part of \eqref{recon} with $-f'$ eliminates the spatial constant; the negative-energy contribution tends to zero, whereas the left-hand side converges to $\langle q_x,f\rangle$. We thus obtain $V_{h_k}\to q_x$ in the tested $L^1(\mu)$ sense. Approximating each $h_k$ in the corresponding weighted $L^1$ norm by a real-valued smooth compactly supported function produces the sequence $h_n$ and proves \eqref{reconstructdir}.
\end{proof}

\begin{proposition} \label{ergodic}
Under the hypotheses of Lemma \ref{ibp},
 $H(q)=\int H(\widetilde q)\,\dd\mu(\widetilde q)$ almost surely.
\end{proposition}
\begin{proof}
Fix a cylinder test $G$ and choose, by Lemma~\ref{reconstruct}, a sequence $h_n$ adapted to its finite family of spatial tests $f_i$. Since the derivatives of the cylinder function and $H$ are bounded, we may pass to the limit in \eqref{ibpgoal} and obtain $\int H D_{q_x}G\,\dd\mu=0$. For each $y$, the translate $G\circ\tau_y$ is again a smooth bounded cylinder function. Moreover, the difference quotients of $\langle\tau_yq,f_i\rangle$ converge in $L^2(\mu)$ to $\langle\partial_x\tau_yq,f_i\rangle$, because the corresponding difference quotients of the translated test functions converge in $L^2(\R)$ and white-noise pairing is an isometry. The bounded, continuous first derivatives of the cylinder function and the mean-value formula then give convergence of the difference quotients of $G(\tau_yq)$ in $L^1(\mu)$ by Cauchy--Schwarz. This convergence is preserved after multiplication by the bounded function $H$, so differentiation under the integral is justified and yields
\[
 \frac{\dd}{\dd y}
 \int H(q)G(\tau_yq)\,\dd\mu(q)=0.
\]
Letting $y\to+\infty$ and using spatial mixing of white noise, we obtain $\int HG\,\dd\mu=\E H\,\E G$. Density of smooth bounded cylinder functions in  $L^1$ space completes the proof.
\end{proof}

\begin{remark}
Only positive-energy eigenfunctions are needed in the mixing argument: Proposition~\ref{escape} gives their local escape, and the high-energy resolvent expansion \eqref{recon} shows that the negative-energy contribution is asymptotically negligible. Thus the positive-energy spectral subspace alone suffices to recover the spatial-translation generator.
\end{remark}

\section{Covariance of the deformations and proof of mixing}\label{sec:mix}
\subsection{Covariance with the regularized dynamics}
Fix $k$ and retain the notation for the coefficients in \eqref{coef}. We first derive the analogue of Lemma~\ref{lem:atom-evolution} along the regularized trajectory $q_k(t)=\phik_tq$. Integrating \eqref{regg} by parts in the spatial variable gives
 \[
 \partial_t\left(\int_{\R}f(x)g_z(t,x)\,\dd x\right)
 =-\int_{\R}g_z(t,x)
 \bigl(a_{k,z}(t,x)f'(x)+2a_{k,z}'(t,x)f(x)\bigr)\,\dd x.
 \]

For each fixed $k$, the initial identity is available on the nonempty open subset of strictly admissible parameters satisfying $|\zeta|<10|k|$ and excluding $z_1,z_2$. The same countable determining families and local Herglotz bounds used in Proposition~\ref{greenev} allow analytic continuation of the tested integrated identity to each half-plane with its pole removed; these punctured half-planes are connected.

On a neighborhood of any compact real energy interval $\Delta$, the coefficients and their spatial derivatives are analytic in $z$, real-valued when $z=\lambda\in\R$, and have local moments of every finite order, uniformly on compact subsets of the spectral parameter domain; this follows from \eqref{coef} and the estimates after \eqref{imag}. To pass to the real axis, consider, for example, the term involving $a_{k,z}$:
\begin{align*}
 \Im(a_{k,E+i\varepsilon}g_{E+i\varepsilon})
 &=a_{k,E}\Im g_{E+i\varepsilon}\\
 &\quad+\Im\big((a_{k,E+i\varepsilon}-a_{k,E})g_{E+i\varepsilon}\big).
\end{align*}
By \eqref{coef} and \eqref{epsm}, the energy integral of the second term over the support of the spectral test is bounded by $C\varepsilon(1+|\log\varepsilon|)$ times a product of local Green-function norms at $z_*,z_1,z_2$; the same estimate holds for $a_{k,z}'$. H\"older's inequality and stationarity make these products integrable over bounded spacetime windows. The first term converges by the Poisson-kernel approximation with the continuous, compactly supported energy test $a_{k,E}\varphi(E)$ at each $(t,x)$. Its absolute integral is controlled by the weighted spectral mass in \eqref{herg} times local coefficient suprema, an integrable product because \eqref{imag} bounds the weighted mass by local Green-function norms with moments of every finite order. We may therefore evaluate the resulting signed-measure identity at each atom and obtain
\begin{equation}\label{regrho}
 \partial_t\rho_\lambda=a_{k,\lambda}\rho_\lambda'-a_{k,\lambda}'\rho_\lambda
\end{equation}
in the tested integral sense, on a common event with the same time convention as in \eqref{atom}.

To rewrite \eqref{regrho} in divergence form, fix a marked eigenfunction $\psi=\psi_\lambda$ and let $u_\pm$ be the Weyl solutions at $z\notin\R$; set
\[
 W_\pm=\psi u_\pm'-\psi' u_\pm, \quad B_z=\frac{W_-W_+}{W}.
\]
The system \eqref{ode} gives $W_\pm'=(\lambda-z)\psi u_\pm$, and hence
\begin{equation}\label{B}
 B_z'=(\lambda-z)(\rho_\lambda g_z'-\rho_\lambda'g_z), \quad
 B_z=\rho_\lambda w_z-\tfrac12\rho_\lambda'g_z'+\sigma_\lambda g_z.
\end{equation}
Here the Weyl solutions and eigenfunctions are ordinary $\mathcal{C}^1$ functions; the derivatives of the Wronskians are continuous because the singular-potential terms cancel. Substituting \eqref{B} into \eqref{regrho} gives
\begin{align}
 \partial_t\rho_\lambda&=\partial_x\mathcal F_{k,\lambda},
 \label{flux}\\
 \mathcal F_{k,\lambda}
 &=c_k\rho_\lambda+\sum_{\ell=1}^2
 \frac{b_\ell B_{z_\ell}}{2(\lambda-z_\ell)^2}.
 \label{fluxdef}
\end{align}
where both quantities are set to zero at times when the mark is absent.

\begin{lemma} \label{regtight}
For each fixed $k$, the eigenvalue set is preserved at the times specified above, and for every initial eigenvalue the associated normalized densities are uniformly tight over those times in $[-T,T]$, for each $T>0$. Moreover
\begin{align}
 \partial_t I_\lambda(t,x)&=\mathcal F_{k,\lambda}(t,x),
 \label{It-evolution}\\
 I_\lambda(t,x)&=\int_{-\infty}^x\rho_\lambda(t,y)\,\dd y.
 \label{It}
\end{align}
where the integrated identity holds also at the prescribed endpoint times.
\end{lemma}
\begin{proof}
Fix a bounded energy interval $\Delta$. The local moment bounds for $g_{z_\ell}$, $g_{z_\ell}'$, and $w_{z_\ell}$ established after \eqref{imag}, together with \eqref{cacc} and $|\rho_\lambda'|\le\rho_\lambda+\sigma_\lambda$, imply
\begin{equation}\label{fluxbound}
\begin{aligned}
 \sup_{\lambda\in\Delta}
 \int_{|x|\le2R}|\mathcal F_{k,\lambda}(q,x)|\,\dd x
 &\le C_{k,\Delta}M_R(q),\\
 \E M_R&\le C_{k,\Delta,\delta}R^\delta
  \quad\text{for every }\delta>0.
\end{aligned}
\end{equation}
We may choose $M_R$ as the maximum over $|j|\le3R$ of the product of $1+B_j^2$ and one plus the local suprema of the Green quantities appearing for $\ell=1,2$. The local eigenfunction masses have bounded overlap, and their sum is controlled by the normalization. Since every factor in this product has moments of all finite orders, uniformly in $j$, for sufficiently large $p$ we have
\[
 \E\max_{|j|\le3R}|X_j|
 \le\left(\sum_{|j|\le3R}\E|X_j|^p\right)^{1/p}
 \le C_pR^{1/p}.
\]
This proves the second bound in \eqref{fluxbound}. Since $q_k(t)$ has law $\mu$ at every deterministic time, stationarity, Fubini's theorem, and summability along dyadic values of $R$ (with $\delta<1$) give
\[
 \frac1R\int_{-T}^TM_R(q_k(t))\,\dd t\longrightarrow0
 \quad\text{a.s.}
\]

Testing \eqref{flux} against $\chi_R$ and using the preceding estimate, we obtain
\[
 \sup_{|t|\le T}
 \left|\int_{\R}\chi_R(x)\rho_\lambda(t,x)\,\dd x
 -\int_{\R}\chi_R(x)\rho_\lambda(0,x)\,\dd x\right|
 \le\frac{C}{R}\int_{-T}^TM_R(q_k(t))\,\dd t
 \longrightarrow0,
\]
The supremum is taken over the good times, and the estimate is uniform for $\lambda\in\Delta$. For each fixed path, the bound follows from the signed-measure argument used in the proof of \eqref{atom}, now applied to \eqref{regrho}; a countable exhaustion of the energy axis and a countable determining family of spatial tests produce a common full-measure event. At good times the total mass is either zero or one, so letting $R\to\infty$ proves preservation of the eigenvalue set. If the eigenvalue is present initially, its initial cutoff mass tends to one, and the same estimate yields
\[
 \sup_{|t|\le T}\int_{|x|>2R}\rho_\lambda(t,x)\,\dd x
 \longrightarrow0
\]
over the good times. This proves the required finite-time tightness without differentiating the eigenvalues.

We next identify the evolution of the cumulative mass. By \eqref{flux}, the spatial derivative of
\[
 I_\lambda(t,x)-I_\lambda(0,x)
 -\int_0^t\mathcal F_{k,\lambda}(r,x)\,\dd r
\]
vanishes, so this expression is constant in $x$. Testing this constant against an averaging function of integral one, supported in $[-2R,-R]$ and bounded by $C/R$, shows that it vanishes: the endpoint terms tend to zero by the tightness just proved, and the flux term tends to zero by \eqref{fluxbound}. This gives the integrated form of \eqref{It-evolution}. Moreover, on every bounded spatial interval $J$, \eqref{fluxbound} implies
\[
 \int_{-T}^T\int_J|\mathcal F_{k,\lambda}(t,x)|\,\dd x\,\dd t<\infty.
\]
Fubini's theorem consequently gives, for almost every $x\in J$, an absolutely continuous representative
\[
 I_\lambda(0,x)+\int_0^t\mathcal F_{k,\lambda}(r,x)\,\dd r,
\]
This representative agrees with the cumulative mass for almost every $(t,x)$ and, for almost every $x$, at every prescribed endpoint. A countable exhaustion of the spatial line makes the representatives consistent on overlapping bounded intervals. Since they are continuous in time and agree almost everywhere with the cumulative mass, they take values in $[0,1]$ at every time. The ordinary chain rule for absolutely continuous functions therefore applies to every smooth function defined on a neighborhood of $[0,1]$, including the logarithm required in the covariance argument.
\end{proof}

Lemma~\ref{regtight} shows that the point spectra at time zero and at every prescribed deterministic time $t$ coincide. Stationarity and Tonelli's theorem then imply that $\whmu_\Delta$ is invariant under $\widehat\Phi_t^{(k)}(q,\lambda)=(\phik_tq,\lambda)$, without using covariance. This invariance, combined with Proposition~\ref{markedinv}, will yield the time-integrability estimates needed for the transformed orbit.

The uniqueness argument in the covariance proof also requires a comparison estimate for weighted diagonal resolvents at two different potentials. We isolate this estimate because, for nondecaying potentials, the infinite-volume resolvent identity must first be justified.

\begin{lemma}\label{lem:weighted-comparison}
Fix $z=-k^2$, $0<\alpha<\frac14$, $a(x)=\langle x\rangle^\alpha$, and $\kappa=|k|$. Let $q_1,q_2$ be typical real potentials with $e^{-a}q_i\in H^{-1}_\kappa$. Write $R_i=R_z(q_i)$ and $d=q_1-q_2$. Use the cutoffs $\varphi_L$ of \cite{KMV}*{(5.1)}, which equal one in a fixed fraction of $[-L,L]$, have uniformly bounded first derivatives, and vanish outside a fixed multiple of this interval. Put
\[
 X_i=\|e^{2a}\varphi_L R_i e^{-2a}\|_{H^{-1}_\kappa\to H^1_\kappa}, \quad
 Y_i=\|e^a R_i e^{-2a}\|_{H^{-1}_\kappa\to H^1_\kappa}.
\]
Assume that $X_i,Y_i<\infty$ for $i=1,2$. Then, with $c>0$ independent of $L$,
\begin{equation}\label{weightedcomp}
 \begin{split}
 &\|e^{-4a}(g_z(q_1)-g_z(q_2))\|_{L^2}\\
 &\quad\le C_\kappa X_1X_2\|e^{-4a}d\|_{H^{-1}_\kappa} +C_{\kappa,\alpha}e^{-cL^\alpha}Y_1Y_2\|e^{-a}d\|_{H^{-1}_\kappa}.
 \end{split}
\end{equation}
\end{lemma}
\Needspace{5\baselineskip}
\begin{proof}
Throughout the proof, a weighted resolvent denotes the bounded extension of its action on compactly supported inputs. We first justify the resolvent identity by fixing $x$ and setting $u_i=R_i\delta_x$. The bound $Y_i<\infty$ gives $e^a u_i\in H^1_\kappa$, since $e^{2a}\delta_x=e^{2a(x)}\delta_x\in H^{-1}_\kappa$. The distributional identity $(L_{q_i}-z)u_i=\delta_x$ follows by approximating $\delta_x$ with smooth, compactly supported functions in $H^{-1}$ and using the local weighted resolvent bound. The $H^1$ evaluation estimate makes the local kernel continuous, so $u_i(x)=g_z(x;q_i)$. We now test the two weak equations against $\chi_Ru_2$ and $\chi_Ru_1$, respectively, using the bilinear rather than sesquilinear pairing, and subtract the resulting identities to obtain
\[
 \ip{d}{\chi_Ru_1u_2}
 +\int_{\R}\chi_R'(y)
 \bigl(u_1'(y)u_2(y)-u_2'(y)u_1(y)\bigr)\,\dd y
 =\chi_R(x)\bigl(u_2(x)-u_1(x)\bigr).
\]
Compactly supported $H^1$ approximation justifies these tests. Since $u_i\in H^1$ and $\|\chi_R'\|_\infty=O(R^{-1})$, the term containing $\chi_R'$ tends to zero as $R\to\infty$. The remaining pairing converges to $\langle e^{-a}d,e^a u_1u_2\rangle$, because the one-dimensional product inequality gives $e^a u_1u_2\in H^1$ and its cutoff converges in $H^1$. We therefore obtain
\begin{equation}\label{diagweighted}
 g_z(x;q_1)-g_z(x;q_2)=-\ip{d}{(R_1\delta_x)(R_2\delta_x)},
\end{equation}
where the pairing is understood with these weights. 

We next establish the trace estimate needed to integrate \eqref{diagweighted}. Let $Q=(-\partial_x^2+\kappa^2)^{-1/2}$. Its induced Sobolev norms are equivalent to $H^{\pm1}_\kappa$ for fixed $\kappa$. If $m\in H^{-1}_\kappa$, the multiplication operator between $H^1$ and $H^{-1}$ satisfies
\[
 \|QmQ\|_{\mathfrak S_2}\le C_\kappa\|m\|_{H^{-1}_\kappa}.
\]
Here $\mathfrak S_2$ denotes the Hilbert--Schmidt class on $L^2(\R)$. For smooth $m$, the square of the Hilbert--Schmidt norm is, up to the Fourier normalization, the integral of
\[
 \frac{|\widehat m(\xi-\eta)|^2}{(\xi^2+\kappa^2)(\eta^2+\kappa^2)}
\]
over $(\xi,\eta)\in\R^2$. Integrating in one variable gives a constant multiple of $[\kappa((\xi-\eta)^2+4\kappa^2)]^{-1}$ as a function of the difference variable; equivalently, this follows by Fourier transforming the square of the free resolvent kernel. The desired estimate then extends by density to every $m\in H^{-1}_\kappa$. In particular, $\|QhQ\|_{\mathfrak S_2}\le C_\kappa\|h\|_2$ whenever $h\in L^2$. For bounded operators $A_i:H^{-1}_\kappa\to H^1_\kappa$, the diagonal of $S=A_1mA_2$ tested against $h\in \mathcal{C}_c^\infty$ is
\[
 \int_{\R}h(x)\ip{\delta_x}{S\delta_x}\,\dd x
 =\operatorname{Tr}\{(Q^{-1}A_1Q^{-1})(QmQ)(Q^{-1}A_2Q^{-1})(QhQ)\}.
\]
For a rigorous justification, represent $QhQ$ as the integral of rank-one operators $h(x)(Q\delta_x)\otimes(Q\delta_x)$, using the standard complex Hilbert-space convention for the rank-one operator generated by the real vector $Q\delta_x$. If $h$ is compactly supported, this integral converges in trace norm because $\|Q\delta_x\|_2$ is finite and independent of $x$. Taking the trace against the bounded operator $Q^{-1}SQ^{-1}$ gives the diagonal pairing, also when $S$ is complex-valued. The Hilbert--Schmidt ideal inequality consequently bounds this pairing by $C_\kappa\|A_1\|\|A_2\|\|m\|_{H^{-1}_\kappa}\|h\|_2$.

We now split the product in \eqref{diagweighted} by inserting $\varphi_L^2+(1-\varphi_L^2)$ between the two resolvent rows. For the first contribution, after multiplication by $e^{-4a(x)}$, choose
\[
 A_1=e^{-2a}R_1\varphi_Le^{2a},\quad m=e^{-4a}d,\quad A_2=e^{2a}\varphi_LR_2e^{-2a}.
\]
The operator norms of $A_1$ and $A_2$ are $X_1$ and $X_2$, respectively; for the first factor this follows by transposition in Sobolev duality, using symmetry of the resolvent kernel, or equivalently by taking the adjoint and complex conjugate. For the second contribution, set
\[
 A_1=e^{-2a}R_1e^a,\quad m=e^{-2a}(1-\varphi_L^2)d,\quad A_2=e^aR_2e^{-2a}.
\]
The corresponding operator norms are $Y_1,Y_2$. These factorizations first hold as pointwise weak-pairing identities for compactly supported inputs, as in \eqref{diagweighted}, and then extend to the bounded weighted Sobolev operators; distributions are multiplied only through the element $m\in H^{-1}_\kappa$. Since both $(1-\varphi_L^2)e^{-a}$ and its first derivative are bounded by $C_\alpha e^{-cL^\alpha}$, the multiplication estimate on $H^{-1}_\kappa$ yields
\[
 \|e^{-2a}(1-\varphi_L^2)d\|_{H^{-1}_\kappa}\le C_{\kappa,\alpha}e^{-cL^\alpha}\|e^{-a}d\|_{H^{-1}_\kappa}.
\]
Applying the two diagonal estimates and taking the supremum over compactly supported smooth $h$ with $\|h\|_2\le1$, we obtain \eqref{weightedcomp} by density in $L^2$. Replacing $z$ by $\bar z$ gives the same constants and operator norms because the potentials are real. This completes the proof of the comparison estimate.
\end{proof}

For typical potentials, the finiteness of $X_i$ and $Y_i$ follows from Corollary 5.3 of \cite{KMV}. We henceforth work on the intersection of the corresponding full-measure events over dyadic $L$ and the rational exponents used below. We can then combine Lemma~\ref{lem:weighted-comparison} with marked invariance and finite-time tightness to establish covariance.

\begin{proposition}\label{cov}
For fixed $k$ and $s$, for $\whmu_\Delta$-almost every mark and any prescribed countable set of deterministic times,
\begin{equation}\label{covid}
 \phik_t(T_{\lambda,s}q)=T_{\lambda,s}(\phik_tq).
\end{equation}
\end{proposition}
\Needspace{5\baselineskip}
\begin{proof}
\textit{Step 1. Double commutation of the Weyl solutions.}
Set $\eta=e^s-1$,
 $C_s=\frac{\eta}{1+\eta I_\lambda}$, and
 $\widetilde q=q-2\partial_x(C_s\rho_\lambda)$. Then $C_s'=-C_s^2\rho_\lambda$. At a good time the Weyl solutions of the transformed potential are
\begin{equation}\label{weyltrans}
 \widetilde u_\pm=u_\pm-\frac{C_s\psi W_\pm}{\lambda-z}.
\end{equation}
To verify \eqref{weyltrans}, write $p=C_s\psi$ and $d=\lambda-z$. By \eqref{newpsi}, $(-\partial_x^2+\widetilde q-\lambda)p=0$, while $\widetilde q-q=-2(p\psi)'$. If $u$ is either Weyl solution and $W_u=\psi u'-\psi'u$, then $W_u'=d\psi u$, and the distributional product rule yields
\begin{align*}
 (-\partial_x^2+\widetilde q-z)(\frac{pW_u}{d})
 &=pW_u-2p'\psi u-p(\psi'u+\psi u')\\
 &=-2(p\psi)'u.
\end{align*}
It follows that \eqref{weyltrans} solves the transformed eigenvalue equation. The coefficient matrix mapping $(u,u')$ to $(\widetilde u,\widetilde u')$ is
\[
 \begin{pmatrix}
 1+\dfrac{p\psi'}{d}&-\dfrac{p\psi}{d}\\[3pt]
 \dfrac{p'\psi'}{d}-p\psi&1-\dfrac{p'\psi}{d}
 \end{pmatrix}.
\]
Its determinant is
 $1+\frac{p\psi'-p'\psi-p^2\psi^2}{d}=1$ since $C_s'=-C_s^2\psi^2$. Hence the Wronskian is unchanged. At either corresponding endpoint of the line,
\[
 \int |\psi(x)u_\pm(x)|\,\dd x<\infty
\]
by Cauchy--Schwarz. Thus $W_\pm'=(\lambda-z)\psi u_\pm$ implies that $W_\pm$ has a finite limit at that end. To identify this limit, apply the local form estimate in Lemma~\ref{local} to the Weyl equation at the fixed nonreal energy $z$, with $|z|$ in place of $\lambda$. On consecutive unit intervals near the relevant endpoint, this gives
\[
 \int_j^{j+1}
 \bigl(|u_\pm(x)|^2+|u_\pm'(x)|^2\bigr)\,\dd x
 \le C_z(1+B_j^2)
 \int_{j-2}^{j+2}|u_\pm(x)|^2\,\dd x.
\]
The right-hand side is bounded by a polynomial in $|j|$, because $u_\pm$ is square integrable on the corresponding half-line and the Brownian local suprema grow at most polynomially almost surely. We can therefore choose a point in each such unit interval at which $|u_\pm|+|u_\pm'|$ has a polynomial bound in $|j|$. The exponential decay of $\psi$ and $\psi'$ then forces $W_\pm$ to tend to zero along this sequence, and hence its full limit at the corresponding endpoint is zero. It follows that $W_\pm$ is $(\lambda-z)$ times the oriented integral of $\psi u_\pm$ from that endpoint to $x$, so it is bounded on the half-line. Since $C_s$ is bounded and $\psi\in L^2$, the correction term in \eqref{weyltrans} is square integrable at that endpoint. Thus the transformed solutions are precisely the Weyl solutions, and expanding their product using \eqref{B} gives
\begin{equation}\label{gtrans}
\begin{aligned}
 \widetilde g_z-g_z
 =\frac{-C_sB_z'+C_s^2\rho_\lambda B_z}{(\lambda-z)^2} =-\frac{\partial_x(C_sB_z)}{(\lambda-z)^2}.
\end{aligned}
\end{equation}

\textit{Step 2. Evolution equation for the transformed orbit.}
Along $q_k(t)$, Lemma~\ref{regtight} justifies the chain rule for $\log(1+\eta I_\lambda)$ and gives its time derivative as $C_s\mathcal F_{k,\lambda}$. Consequently,
\begin{align*}
 \partial_t\widetilde q
 =\partial_tq_k-2\partial_x^2(C_s\mathcal F_{k,\lambda}) =c_k\partial_x\widetilde q+\sum_{\ell=1}^2 b_\ell\partial_x\widetilde g_{z_\ell},
\end{align*}
by \eqref{regflow}, \eqref{flux} and \eqref{gtrans}. By \eqref{It}, this identity holds in the tested integral sense, including at the initial time and at every prescribed endpoint. We now verify explicitly the good-solution hypotheses in \cite{KMV}*{Definition 6.1}.

\textit{Step 3. Time-integrability from marked invariance.}
Fix $T>0$. By Lemma~\ref{regtight}, for almost every marked initial condition there is a finite integer $R$ such that $m_R(q_k(t),\lambda)\ge\frac12$ for almost every $|t|\le T$. If $A\ge0$ belongs to $L^2(\mu)$, invariance of the two marked transformations gives
\begin{align*}
 &\int\int_{-T}^T
 m_R(q_k(t),\lambda)A(T_{\lambda,s}q_k(t))
 \,\dd t\,\dd\widehat\mu_\Delta\\
 &=2T\int m_R(q,\lambda)A(T_{\lambda,s}q)
 \,\dd\widehat\mu_\Delta\\
 &\le2Te^{|s|}\int A(q)
 \left(\sum_{\lambda\in\Delta}m_R(q,\lambda)\right)
 \,\dd\mu(q)<\infty.
\end{align*}
Lemma~\ref{local} gives the final bound. Taking the countable union over $R\in\mathbb N$, we conclude that
\[
 \int_{-T}^T A(\widetilde q(t))\,\dd t<\infty
 \quad\text{for almost every mark}.
\]

Now fix a rational exponent $0<\alpha<\frac14$, set $a(x)=\langle x\rangle^\alpha$, and let $\|\cdot\|_\kappa$ denote the operator norm from $H^{-1}_\kappa$ to $H^1_\kappa$ used in \cite{KMV}, with $\kappa=|k|$. Corollary 5.3 of \cite{KMV} implies that both
\begin{equation}\label{goodA}
 \|e^a R_{-k^2}e^{-2a}\|_\kappa^4,
  \quad \sum_{m\ge1}(1+m)^{-4}\|e^{2a}\varphi_{2^m}R_{-k^2}e^{-2a}\|_\kappa^2
\end{equation}
belong to $L^2(\mu)$. Here $\varphi_{2^m}$ is the cutoff from \cite{KMV}. The second assertion follows from (5.8) of that work, which bounds the $L^2(\mu)$ norm of each squared operator norm by $C(1+m)^2$. The marked estimate above therefore yields conditions (6.3) and (6.4) of \cite{KMV} for the transformed orbit, with logarithmic exponent at most four, after increasing it if necessary. Taking a countable intersection makes these bounds simultaneous for all rational $\alpha$.

\textit{Step 4. Uniform weighted bounds.}
The original orbit satisfies condition (6.2) of \cite{KMV} with some exponent $\alpha_0<\frac14$. By localization and the bounded inverse of the derivative modulo constants, this gives an $L^2$ bound $C_Te^{C\langle j\rangle^{\alpha_0}}$ for the primitive normalized to have zero mean on a fixed unit neighborhood of each integer $j$. Applying Lemma~\ref{local} to these $L^2$ primitives and then using Sobolev embedding, we obtain a polynomial bound in the local primitive norm for $\|\psi_\lambda\|_{H^1(j,j+1)}$, uniformly over the good times; here we use $\|\psi_\lambda\|_2=1$ and $\lambda\in\Delta$. Thus, for any rational $\alpha\in(\alpha_0,\frac14)$, summing the local estimates shows that $e^{-a}C_s\rho_\lambda$ is uniformly bounded in $L^2$. The derivative estimate in $H^{-1}$ then proves (6.2) for $\widetilde q$.

\textit{Step 5. Duhamel formula and a continuous time representative.}
Testing the local integral equation for $\widetilde q$ against the translated spatial test function gives the transport Duhamel formula (6.5) of \cite{KMV}. More precisely, after inserting a compactly supported smooth temporal cutoff, use $x\mapsto f(x-c_k(t-r))$ as the spatial test for $0\le r\le t$. Its support remains in a fixed compact set for bounded $t$, and its time derivative cancels the transport term in the dual equation. Approximation by finite sums of separated time and space tests, together with local integrability of the right-hand side, justifies this test and yields the transport integral identity. The identity for fixed spatial tests already obtained above identifies the transformed distribution with its weakly continuous integral representative at every prescribed endpoint; negative times are handled by the oriented integral. To construct this representative in the weighted space, apply the marked estimate to
\[
 A(q)=\|e^{-a}g_{z_1}(q)\|_{L^2}+\|e^{-a}g_{z_2}(q)\|_{L^2},
\]
which has a finite second moment by stationarity and the local Green-function moment bounds. The forcing is therefore integrable in exponentially weighted $H^{-1}$ on bounded time intervals. Indeed, writing the weighted derivative as $\partial_x(e^{-a}g_z)+a'e^{-a}g_z$ gives
\[
 \|e^{-a}\partial_x g_z\|_{H^{-1}_\kappa}\le C_{\alpha,\kappa}\|e^{-a}g_z\|_{L^2}.
\]
For bounded sets of shifts $y$, the multipliers $e^{-a(x)+a(x+y)}$ and their first derivatives are uniformly bounded because $a'$ is bounded. Conjugation by the weight thus gives a locally uniformly bounded translation group on $H^{-1}_\kappa$; strong continuity follows first for smooth, compactly supported functions and then by density. The weighted Duhamel integral is consequently a Bochner integral of an $L^1_tH^{-1}_\kappa$ forcing and is continuous in time. This defines the continuous representative without requiring Green functions at exceptional times, and the fixed-test integral identity shows that it agrees with the previously constructed representative at every prescribed endpoint. Weak compactness in weighted $H^{-1}$ extends the weighted bound to those times. Finally, the representative is tempered because, at good times, its difference from $q_k(t)$ is the derivative of $C_s\rho_\lambda$, whose $L^1$ norm is uniformly bounded; the same bound passes to local distributional limits as a finite measure. The weighted resolvent conditions are time-integral conditions and are therefore unaffected by the choice of representative at exceptional times.

\textit{Step 6. Uniqueness by weighted comparison.}
By Proposition~\ref{markedinv}, the orbit $q^*(t)=\phik_t(T_{\lambda,s}q)$ is a canonical good solution for almost every mark. Both $q^*$ and $\widetilde q$ satisfy the Duhamel identity at every time in weighted $H^{-1}$. Choose a rational $\alpha<1/4$ larger than the two exponents appearing in condition (6.2) of \cite{KMV}; the bound remains valid with this larger exponent. For $q^*$, conditions (6.3) and (6.4) hold for every rational $\alpha$ almost surely by stationarity and Corollary 5.3 of \cite{KMV}, while for $\widetilde q$ they follow from the marked estimates above. Hence all three bounds hold with this common exponent, after increasing the logarithmic power in (6.4) if necessary.

Write $d=\widetilde q-q^*$, $a=\langle x\rangle^\alpha$ and $M(t)=\|e^{-4a}d(t)\|_{H^{-1}_\kappa}^2$. Multiplication by a smooth bounded function with bounded first derivative acts boundedly on $H^{-1}_\kappa$ by duality. The equation for $e^{-4a}d$ is a transport equation with speed $c_k$ and forcing given by $4c_ka'e^{-4a}d$ together with the weighted derivative of the Green-function difference. The Duhamel estimates above show that these terms are integrable in time with values in $H^{-1}_\kappa$. Composing with the inverse transport group therefore makes the weighted difference absolutely continuous in $H^{-1}_\kappa$, and the Hilbert-space energy identity yields, for almost every time,
\[
 |M'(t)|\le C_k M(t)+C_k\sqrt{M(t)}\,\|e^{-4a}(g_z(\widetilde q(t))-g_z(q^*(t)))\|_2.
\]
Since the transport group is unitary, its generator makes no contribution to the energy identity, and the remaining terms are controlled using bounded multiplication by $a'$ and the identity $e^{-4a}\partial_xf=\partial_x(e^{-4a}f)+4a'e^{-4a}f$, which implies $\|e^{-4a}\partial_xf\|_{H^{-1}_\kappa}\le C_\kappa\|e^{-4a}f\|_2$. The conjugate spectral parameter is treated by reality, and we now apply Lemma~\ref{lem:weighted-comparison} to the two potentials along the good trajectories. Their uniform weighted bounds imply that $\|e^{-a}d\|_{H^{-1}_\kappa}$ is bounded by a finite path-dependent constant. Writing $X_i,Y_i$ for the corresponding operator norms, Young's inequality gives, with constants independent of $L$,
\[
 |M'(t)|\le C_{k,T}(1+X_1X_2+Y_1^2Y_2^2)M(t)+C_{k,T}e^{-2cL^\alpha}.
\]
By (6.4) and Cauchy--Schwarz, the time integral
\[
 \int_{-T}^T X_1(t)X_2(t)\,\dd t
\]
is bounded by
 \[
 \left(\int_{-T}^T X_1(t)^2\,\dd t\right)^{\frac12}
 \left(\int_{-T}^T X_2(t)^2\,\dd t\right)^{\frac12}
 =O\bigl(1+[\log L]^C\bigr),
 \]
whereas the time integral of $Y_1^2Y_2^2$ is finite by (6.3) and Cauchy--Schwarz. Since $M(0)=0$, Gronwall's inequality, applied forward and backward from the origin, gives
\[
 \sup_{|t|\le T} M(t)\le C_{k,T}\exp\{-2cL^\alpha+C_{k,T}(1+[\log L]^C)\}.
\]
Letting $L\to\infty$ proves equality of the two representatives and completes the uniqueness argument of Proposition 6.8 in \cite{KMV}, with the time-integrability hypotheses verified for the transformed orbit. We thus obtain \eqref{covid} at every prescribed endpoint; intersecting the resulting full-measure events over integer $T$ completes the proof.
\end{proof}

\subsection{Passage to the KdV flow}
\begin{lemma}\label{upper}
Suppose $q_n\to q$ in $H^{-1}_{\loc}$, $L_{q_n}\psi_n=\lambda\psi_n$, $\|\psi_n\|_2=1$, and $L_q$ is limit point at both ends with simple eigenvalues. For every bounded interval $J$,
\begin{equation}\label{uppermass}
 \limsup_{n\to\infty}\int_J|\psi_n(x)|^2\,\dd x
 \le\int_J\rho_\lambda(x;q)\,\dd x.
\end{equation}
\end{lemma}
\begin{proof}
Choose a subsequence along which the left-hand side of \eqref{uppermass} converges to its limsup. The local primitives may be chosen to converge in $L^2_{\loc}$, and Lemma~\ref{local} then gives uniform local $H^1$ bounds for $\psi_n$. Rellich compactness and a diagonal extraction yield local strong convergence in $L^2$ and weak convergence in $H^1$ to some $\psi$. Since $q_n\to q$ strongly in $H^{-1}_{\loc}$ and $f\psi_n\rightharpoonup f\psi$ in $H^1$ for every compactly supported smooth $f$, the potential term in the eigenvalue equation passes to the limit. Fatou's lemma gives $\psi\in L^2$ with $\|\psi\|_2\le1$, and $\psi$ solves the limiting eigenvalue equation. The limit-point property implies that any nonzero such solution is an eigenfunction of $L_q$; simplicity then gives $\psi=c\psi_\lambda$ with $|c|\le1$, or $\psi=0$ if $\lambda$ is not an eigenvalue. This proves \eqref{uppermass}.
\end{proof}

\begin{proposition}\label{asymp}
For every rational $s$, compact $\Delta\Subset(0,\infty)$, and deterministic sequence $t_n\to+\infty$, one has
\begin{equation}\label{asympid}
 \Phi_{t_n}(T_{\lambda,s}q)-\Phi_{t_n}q\longrightarrow0\quad\text{in }\D'(\R)
\end{equation}
for $\whmu_\Delta$-almost every mark.
\end{proposition}
\begin{proof}
Theorem 7.1 of \cite{KMV} gives convergence of the dyadic regularized flows to the KdV flow in local $H^{-1}$ in probability at each fixed time. We may therefore extract a subsequence that converges almost surely simultaneously at the countable collection of times $t_n$. Since $\mu$-null sets pull back to marked null sets, Proposition~\ref{markedinv} gives the same convergence when the initial datum is transformed. By covariance \eqref{covid} and the definition of the double commutation, for each fixed spatial test $f$ and each $t_n$ we have
\begin{align*}
 &|\ip{\phik_{t_n}(T_{\lambda,s}q)-\phik_{t_n}q}f|\\
 & \quad\le2(e^{|s|}-1)\|f'\|_\infty
 \int_{\supp f}\rho_\lambda(x;\phik_{t_n}q)\,\dd x.
\end{align*}
Applying Lemma~\ref{upper} along this subsequence gives
\begin{equation}\label{compare}
 |\ip{\Phi_{t_n}(T_{\lambda,s}q)-\Phi_{t_n}q}f|
 \le2(e^{|s|}-1)\|f'\|_\infty
 \int_{\supp f}\rho_\lambda(x;\Phi_{t_n}q)\,\dd x.
\end{equation}
We first establish this estimate on a countable dense family of spatial tests and then extend it to all tests by distributional continuity, using the uniform bound on the right-hand side. Proposition~\ref{escape} shows that this right-hand side tends to zero, proving \eqref{asympid}.
\end{proof}

\subsection{Proof of Theorem \ref{main}}
\begin{proof}
Let
\[
 F(q)=f(\langle q,f_1\rangle,\ldots,\langle q,f_m\rangle),
\]
where $f$ is bounded and Lipschitz on $\R^m$, and $f_1,\ldots,f_m\in\mathcal{C}_c^\infty(\R;\R)$. Let $(t_n)$ be an arbitrary sequence tending to $+\infty$. Since $F\circ\Phi_{t_n}$ is uniformly bounded in $L^\infty(\mu)$ and $L^1(\mu)$ is separable, weak-star compactness of bounded subsets of $L^\infty(\mu)$ is metrizable, so a subsequence converges weak-star in $L^\infty(\mu)$; denote its limit by $H$.

Fix a compact interval $\Delta\Subset(0,\infty)$, a rational $s$, and $K\in L^1(\widehat\mu_\Delta)$. Proposition~\ref{asymp} and bounded convergence imply
\[
 \int K(q,\lambda)
 \bigl(F(\Phi_{t_n}(T_{\lambda,s}q))
       -F(\Phi_{t_n}q)\bigr)
 \,\dd\widehat\mu_\Delta\longrightarrow0.
\]
By Proposition~\ref{markedinv}, we may change variables in the first term using $\widehat T_s$. After this change of variables, each term is the pairing of $F\circ\Phi_{t_n}$ with an $L^1(\mu)$ function obtained by integrating, or equivalently summing over the marks, the corresponding expression involving $K(T_{\lambda,-s}q,\lambda)$ or $K(q,\lambda)$. The $L^1(\mu)$ norms of these functions are bounded by $\|K\|_{L^1(\widehat\mu_\Delta)}$. We may therefore pass to the weak-star limit and obtain
\[
 \int K(q,\lambda)
 \bigl(H(T_{\lambda,s}q)-H(q)\bigr)
 \,\dd\widehat\mu_\Delta=0.
\]
Because $K$ is arbitrary, $H$ is invariant under the marked deformations in the sense required by Proposition~\ref{ergodic}. Applying that proposition on a countable compact cover of $(0,\infty)$ and for all rational $s$ gives
\[
 H=\E_\mu H=\E_\mu F,
\]
where the last equality follows from invariance of $\mu$ under $\Phi_t$. Every weak-star subsequential limit along the arbitrary sequence $(t_n)$ is therefore the same constant, which implies
\[
 F\circ\Phi_t\rightharpoonup^*\E_\mu F
 \quad\text{in }L^\infty(\mu)
  \quad (t\to+\infty).
\]

Bounded Lipschitz cylinder functions are dense in $L^2(\mu)$. Indeed, conditional expectations with respect to the first $m$ pairings from a countable Borel-generating family of spatial tests converge by the martingale convergence theorem, and bounded Lipschitz functions are dense in the $L^2$ space of each resulting finite-dimensional Gaussian law. The Koopman operators are unitary by Corollary 7.5 of \cite{KMV}; hence approximation of $F$ and $G$, followed by Cauchy--Schwarz uniformly in time, extends the mixing identity to all $F,G\in L^2(\mu)$ and proves \eqref{mix}.
\end{proof}

\section*{Acknowledgments}
This work was partially supported by the National Key Research and Development Program of China (Grant No. 2023YFC2206100), the National Natural Science Foundation of China (Grant No. 12231008), and the Fundamental Research Funds for the Central Universities (Grant No. 2026BRSXB003).

\section*{Declarations}
\noindent\textbf{Competing interests.} The authors declare no competing interests.

\noindent\textbf{Data availability.} No datasets were generated or analyzed in this study.

\noindent\textbf{Declaration of AI Assistance.} The authors used ChatGPT-6.2 (OpenAI)  to assist in developing and checking parts of the mathematical arguments and in editing the manuscript. The authors take responsibility for the final content.

\end{document}